\documentclass{amsart}   

\usepackage[T1]{fontenc}
\usepackage{lmodern}           

\usepackage{amsmath, amssymb, amsthm}
\usepackage{mathrsfs, comment}
\usepackage{mathabx}           
\usepackage{thmtools}
\usepackage{thm-restate}

\usepackage[usenames,dvipsnames]{xcolor}
\usepackage{minted}
\usepackage{listings}
\usepackage[normalem]{ulem}
\usepackage{url}
\usepackage[all,arc,2cell]{xy}
\UseAllTwocells
\usepackage{enumerate}
\usepackage[margin=1in]{geometry}

\lstdefinelanguage{Magma}{
  morekeywords={for, in, do, end, if, then, else, elif, while, repeat, until,
                function, return, true, false, intrinsic, require, print, break},
  sensitive=true,
  morecomment=[l]//,
  morecomment=[s]{/*}{*/},
  morestring=[b]"
}
\definecolor{mycolor}{RGB}{150, 0, 0}
\usepackage{hyperref}
\hypersetup{%
  bookmarksnumbered=true,
  bookmarks=true,
  colorlinks=true,
  linkcolor=mycolor,
  citecolor=mycolor,
  filecolor=mycolor,
  menucolor=mycolor,
  pagecolor=mycolor,
  urlcolor=mycolor,
  pdfnewwindow=true,
  pdfstartview=FitBH
}

\def\makeautorefname#1#2{\expandafter\def\csname#1autorefname\endcsname{#2}}
\def\equationautorefname~#1\null{(#1)\null}
\makeautorefname{footnote}{footnote}
\makeautorefname{item}{item}
\makeautorefname{figure}{Figure}
\makeautorefname{table}{Table}
\makeautorefname{part}{Part}
\makeautorefname{appendix}{Appendix}
\makeautorefname{chapter}{Chapter}
\makeautorefname{section}{Section}
\makeautorefname{subsection}{Section}
\makeautorefname{subsubsection}{Section}
\makeautorefname{thm}{Theorem}
\makeautorefname{theorem}{Theorem}
\makeautorefname{cor}{Corollary}
\makeautorefname{lem}{Lemma}
\makeautorefname{prop}{Proposition}
\makeautorefname{pro}{Property}
\makeautorefname{conj}{Conjecture}
\makeautorefname{defn}{Definition}
\makeautorefname{notn}{Notation}
\makeautorefname{notns}{Notations}
\makeautorefname{rem}{Remark}
\makeautorefname{quest}{Question}
\makeautorefname{exam}{Example}
\makeautorefname{ax}{Axiom}
\makeautorefname{claim}{Claim}
\makeautorefname{ass}{Assumption}
\makeautorefname{asss}{Assumptions}
\makeautorefname{con}{Construction}
\makeautorefname{prob}{Problem}
\makeautorefname{warn}{Warning}
\makeautorefname{obs}{Observation}
\makeautorefname{conv}{Convention}

\usepackage{cleveref}

\theoremstyle{plain}
\newtheorem{thm}{Theorem}[section]

\newtheorem{cor}{Corollary}[section]
\newtheorem{prop}{Proposition}[section]
\newtheorem{lem}{Lemma}[section]

\theoremstyle{definition}
\newtheorem{rem}{Remark}[section]
\newtheorem{defn}{Definition}[section]

\newtheorem{notn}{Notation}[section]

\newtheorem{quest}{Question}[section]
\newtheorem{warn}{Warning}[section]

\makeatletter
\let\c@obs=\c@thm
\let\c@cor=\c@thm
\let\c@prop=\c@thm
\let\c@lem=\c@thm
\let\c@prob=\c@thm
\let\c@con=\c@thm
\let\c@conj=\c@thm
\let\c@defn=\c@thm
\let\c@notn=\c@thm
\let\c@notns=\c@thm
\let\c@ax=\c@thm
\let\c@pro=\c@thm
\let\c@ass=\c@thm
\let\c@asss=\c@thm
\let\c@warn=\c@thm
\let\c@quest=\c@thm
\let\c@sch=\c@thm
\let\c@theorem=\c@thm
\let\c@equation=\c@thm
\numberwithin{equation}{section}
\makeatother

\usepackage[style=alphabetic, backend=biber]{biblatex}
\usepackage{subfiles}
\usepackage{quiver}
\DeclareMathOperator{\Aut}{Aut}

\DeclareMathOperator{\Gal}{Gal}

\DeclareMathOperator{\im}{Im}
\DeclareMathOperator{\GL}{\mathrm{GL}}
\DeclareMathOperator{\SL}{\mathrm{SL}}
\DeclareMathOperator{\PSL}{\mathrm{PSL}}
\DeclareMathOperator{\PGL}{\mathrm{PGL}}

\DeclareMathOperator{\Spec}{Spec}

\DeclareMathOperator{\Hom}{Hom}

\newcommand{\F}{\mathbf{F}}

\newcommand{\Z}{\mathbf{Z}}
\newcommand{\Q}{\mathbf{Q}}
\newcommand{\C}{\mathbf{C}}
\newcommand{\R}{\mathbf{R}}
\newcommand{\N}{\mathbf{N}}

\makeatletter
\def\l@subsection{\@tocline{2}{0pt}{2pc}{5pc}{}}
\makeatother

\usepackage{import}
\usepackage[T1]{fontenc}
\usepackage{palatino}

\begin{document}
\title{Congruence Families of $X_\mathrm{ns}^+(\ell)$}
\author{John Moon-Black}
\date{2026}
\maketitle
\begin{abstract}
A major obstacle to Mazur's Program B is the
case where the image of the mod-$\ell$ Galois representation attached to an elliptic curve $E/\mathbf{Q}$ is
contained in the normalizer of a non-split Cartan subgroup. For $\ell>3$, this containment already places
strong restrictions on the images of the mod-$p$ representations of $E$ at
other primes $p$. In this paper, we show that these restrictions become
substantially stronger when $\ell$ lies in a fixed congruence class. In particular, for each $p \in \{2,3,5\}$ we obtain significant restrictions on the $p$-adic Galois image of $E$ that depend on the congruence class of $\ell$. We also supply results concerning entanglements between the $p$-adic and $\ell$-division fields, and an intuitive method to extend some of our results to elliptic curves defined over arbitrary number fields.
\end{abstract}
\section{Introduction}
Given an elliptic curve $E$ defined over a number field $k$ and a natural number $n$, we have an associated mod-$n$ Galois representation $$\rho_{E,n}: \Gal_k\to \Aut(E[n])\cong \GL(2,\Z/n\Z).$$ These representations fit into a projective system giving us an adelic Galois representation $$\rho_E:\Gal_k\to \varprojlim \Aut(E[n])\cong \GL(2,\widehat{\Z}),$$ as well as $\ell$-adic representations $$\rho_{E,\ell^\infty}: \Gal_k\to \varprojlim\Aut(E[\ell^n])\cong \GL(2,\Z_\ell)$$ for every prime $\ell$. When $E$ does not have complex multiplication (CM), Serre's open image theorem \cite{serre1972} tells us that $\rho_E$ has open (equivalently, finite index) image. Mazur's program B is dedicated to classifying which open subgroups of $\GL(2,\widehat{\Z})$ arise as the image of $\rho_E$ for a non-CM $E/k$. 

A significant amount of work throughout the years has gone into Mazur's program B, specifically in the case where $k = \Q$. A classification of closed subgroups of $\SL(2,\Z_\ell)$ from Serre \cite{Serre1968} reduces questions about surjectivity $\ell$-adically to questions about surjectivity mod-$\ell$, and we have come to understand the possible mod-$\ell$ images well with one exception. 

For $\ell\ge 5$, a proper subgroup $H$ of $\GL(2,\F_\ell)$ with full determinant is contained in a Borel subgroup, in the normalizer of a split or non-split Cartan subgroup, or $\ell\equiv \pm 3\pmod{8}$ and $H$ is an exceptional subgroup, meaning it has image in $\PGL(2,\F_\ell)$ isomorphic to $\mathfrak{S}_4$. Applying this to the image of $\rho_{E,\ell}$ for a non-CM $E/\Q$, the Borel case is ruled out for all $\ell>37$ \cite{mazur} and the normalizer of a split Cartan case \cite{BiluParent2011,Bilu2} and exceptional case \cite{serre1972} are ruled out for $\ell>13$.

The case we do not yet fully understand is the case where $E/\Q$ has $\im\rho_{E,\ell}\subseteq C_\mathrm{ns}^+(\ell)$, the normalizer of a non-split Cartan subgroup. For all other maximal subgroups $M$ of $\GL(2,\F_\ell)$, we have a uniform bound above which non-CM $E/\Q$ cannot have mod-$\ell$ contained in $M$, but no bound is known for $M = C_\mathrm{ns}^+(\ell)$. It has been conjectured \cite{zywina2015possibleimagesmodell,SUTHERLAND_2016} that this never occurs for $\ell\ge 13$.

What we do know is that a non-CM $E/\Q$ having mod-$\ell$ contained in $C_\mathrm{ns}^+(\ell)$ for any $\ell>3$ is extremely constricting on the geometry of $E$. Specifically, the work of Lemos \cite{lemos2017serresuniformityconjectureelliptic,lemos2018casesserresuniformityproblem} shows that if $\im\rho_{E,\ell}\subseteq C_{\mathrm{ns}}^+(\ell)$ for some prime $\ell>3$, then the only maximal subgroups of $\GL(2,\F_p)$ which can contain $\im\rho_{E,p}$ for $p>3$ are $C_\mathrm{ns}^+(p)$ and $C_{\mathfrak{S}_4}(p)$, the exceptional subgroup. Combining this with the classification of the exceptional cases for $\ell = 11,13$ \cite{Lig77,balakrishnan2023quadraticchabautymodularcurves}, we have the following:
\begin{prop}[\cite{lemos2017serresuniformityconjectureelliptic,lemos2018casesserresuniformityproblem,PossibleCyclicGL2Fp,serre1972,Lig77,balakrishnan2023quadraticchabautymodularcurves}]\label{motivatingprop}
    Suppose $E/\Q$ is non-CM and there exists some prime $\ell>3$ with $\im\rho_{E,\ell}\subseteq C_\mathrm{ns}^+(\ell)$. Then, for any prime $p\ne \ell$ with $\im\rho_{E,p^\infty}$ a proper subgroup of $\GL(2,\Z_p)$, we have the following:\begin{enumerate}
        \item if $p>5$, then $\im\rho_{E,p}\subseteq C_\mathrm{ns}^+(p)$;
        \item if $p = 5$, then $\im\rho_{E,p}\subseteq C_\mathrm{ns}^+(p)$ or $\im\rho_{E,p}\subseteq C_{\mathfrak{S}_4}(p)$;
    \end{enumerate}
\end{prop}

It is this perspective that motivates the question which is going to be our guiding light:
\begin{quest}
    Given a congruence class $\mathcal{C}$ of primes, suppose $E/\Q$ has $\im\rho_{E,\ell}\subseteq C_\mathrm{ns}^+(\ell)$ for an arbitrary $\ell\in \mathcal{C}$. How much leverage does this give us to improve the conclusions given in \Cref{motivatingprop}?
\end{quest}

We will particularly be focused on what results we can say (under the hypotheses above) about the $p$-adic images for smaller primes $p\ne \ell$, as well as when entanglements occur between the $p^n$ and $\ell$-division fields.

\subsection{Our Results}
For the duration of \Cref{normalizer section}, we will be proving our key preliminary results (see \Cref{master thm}) concerning ramification in the $p$-division field and reduction type of elliptic curves $E/\Q$ with $\im\rho_{E,p}\subseteq C_\mathrm{ns}^+(p)$. When $p>13$, these results are not surprising nor are they necessarily new, but the $p = 5$ case in particular is illuminating as it does not follow suit with other primes. 

This then leads us to \Cref{fib prod}, where we discuss specifically the implications on the $2$-adic and $3$-adic images when any non-CM $E/\Q$ has $\im\rho_{E,\ell}\subseteq C_\mathrm{ns}^+(\ell)$ for $\ell$ in certain congruence classes. Our methods in this section primarily involve applying our general results from \Cref{master thm} carefully, together with a method of dealing with index $2$ subgroups found in \cite{Liang_2019}.

Serre \cite{Serre1968} proved that the only proper closed subgroup of $\SL(2,\Z_3)$ which surjects onto $\SL(2,\F_3)$ is the full inverse image of the unique index $27$ maximal subgroup of $\SL(2,\Z/9\Z)$. In particular, $\im\rho_{E,3^\infty} = \GL(2,\Z_3)$ if and only if $\im\rho_{E,3} = \GL(2,\F_3)$ and $\im\rho_{E,9}$ is not contained in the index $27$ maximal subgroup $H$ of $\GL(2,\Z/9\Z)$. This index $27$ subgroup was then explored in greater depth by Elkies \cite{elkies2006ellipticcurves3adicgalois}, and such is attributed to him. Using this, our first result from \Cref{fib prod} is the following:\begin{thm}\label{thm 1}
    Suppose $E/\Q$ is non-CM with $\im\rho_{E,\ell}\subseteq C_\mathrm{ns}^+(\ell)$ for some prime $\ell\equiv 1\pmod{3}$. Then, either $\im\rho_{E,3^\infty} = \GL(2,\Z_3)$ or $\im\rho_{E,3}\subseteq C_\mathrm{ns}^+(3)$.
\end{thm}

The $2$-adic case is more delicate. Serre's classification of closed subgroups of $\SL(2,\Z_2)$ \cite{Serre1968} leaves us with a number of cases to consider, where it is plausible that an elliptic curve could have full mod-$2$ image but not full mod-$4$ image and even full mod-$4$ image but not full mod-$8$ image. This phenomenon was then classified by the Dokchitser brothers \cite{dokchitser}. They prove that when an elliptic curve $E/\Q$ has full mod-$2$ image and discriminant $\Delta_E\notin -1\cdot (\Q^\times)^2$, it either has full mod-$4$ image or has mod-$4$ image contained in $C_{\mathrm{ns}}^+(4)$. Similarly, they prove that when $E$ has full mod-$4$ image and $\Delta_E\notin \pm 2\cdot (\Q^\times)^2$, $E$ also has full mod-$8$ image. From this, Serre's result tells us that $\im\rho_{E,2^\infty} = \GL(2,\Z_2)$ if and only if $\im\rho_{E,8} = \GL(2,\Z/8\Z)$ when $E$ is non-CM, so this tells us the full $2$-adic story. Building off of this result, we prove the following:
\begin{thm}\label{thm2}
    Suppose $E/\Q$ is non-CM with $\im\rho_{E,\ell}\subseteq C_\mathrm{ns}^+(\ell)$ for some $\ell\equiv 1\pmod{4}$. Then, either $\im\rho_{E,4} =\GL(2,\Z/4\Z)$ or $\im\rho_{E,4\ell}\subseteq C_\mathrm{ns}^+(4\ell)$. If $\ell\equiv 1\pmod{8}$, then the former case can be strengthened to $\im\rho_{E,2^\infty} = \GL(2,\Z_2)$. 
\end{thm}

Finally, in \Cref{etale descent}, we consider the so-called curious case noted by Chiloyan \cite{chiloyan2023classificationcuriousgaloisgroups} that non-CM elliptic curves $E/\Q$ with mod-$3$ image contained in $C_\mathrm{ns}^+(3)$ and exceptional mod-$5$ image actually have mod-$5$ image contained in $C_\mathrm{sp}^+(5)$. In this section, we transition to working directly with modular curves $X_G$, which parameterize elliptic curves with adelic image contained in an open subgroup $G\subseteq \GL(2,\widehat{\Z})$ with $\det G = \widehat{\Z}^\times$ and $-I\in G$. We use a classical identification of twists of curves with certain cohomology classes in order to give sufficient conditions on when these curious instances occur. In the end, we are able to strengthen \Cref{thm 1} as follows:
\begin{thm}
    Suppose $E/\Q$ is non-CM with $\im\rho_{E,\ell}\subseteq C_\mathrm{ns}^+(\ell)$ for some $\ell\equiv 1\pmod{3}$. Further suppose that either $\ell\equiv \pm 2\pmod{5}$ or $\im\rho_{E,3^\infty}\subsetneq \GL(2,\Z_3)$. Then, either $\im\rho_{E,5^\infty} = \GL(2,\Z_5)$ or $\im\rho_{E,5} = C_\mathrm{ns}^+(5)$.
\end{thm}

This final section will also yield an algorithm by which one can check other number fields $k$, to see how this so-called curious case holds for elliptic curves defined over $k$. This of course makes progress on the broader question behind Mazur's program B concerning elliptic curves over arbitrary number fields.

\subsection{Acknowledgements}
This paper is the product of the research conducted as a portion of the author's master's thesis under Dr. Jeremy Rouse at Wake Forest University, and was partially funded by the Wake Forest University mathematics department. The author would like to thank Dr. Rouse for his constant guidance and support through this process.

\subsection{Artificial Intelligence Statement}
This is a purely human written paper, with the assistance of Artificial Intelligence (AI) only being used to look for patterns in the The L-functions and Modular Forms Database \cite{lmfdb}. This assistance came from Claude's Sonnet 5.5 model.

\section{Background}
\subsection{Notation}
We first supply an overview of the notation we adopt throughout the paper.

\subsubsection{Local Fields} First and foremost, our methods are all centered around using the nice properties of local fields to give us a global picture, so the use of local completions and $p$-adic valuations will be commonplace. Throughout this entire paper, we will be fixing algebraic closures $\bar{\Q}$ and $\bar{\Q}_p$, along with a natural embedding $\Gal_{\Q_p}\hookrightarrow \Gal_\Q$. We will always take some arbitrary number field $k$ to be a number field contained in $\bar{\Q}$, and take $k_\mathfrak{p}$ to be the $\mathfrak{p}$-adic completion of $k$ which is contained in $\bar{\Q}_p$. In particular, we will always assume the following diagram of embeddings to commute:
\[\begin{tikzcd}
	{\Gal_{k_\mathfrak{p}}} && {\Gal_{\Q_p}} \\
	\\
	{\Gal_k} && {\Gal_\Q}
	\arrow[from=1-1, to=1-3]
	\arrow[from=1-1, to=3-1]
	\arrow[from=1-3, to=3-3]
	\arrow[from=3-1, to=3-3]
\end{tikzcd}\]

When referring to $\Gal_{k_\mathfrak{p}}$ as a subgroup of $\Gal_k$, we will use $D_\mathfrak{p}$. However, when referring to the \emph{inertia subgroup} $I_\mathfrak{p} := \Gal(\bar{k}_\mathfrak{p}/k_\mathfrak{p}^{nr})\subseteq \Gal_{k_\mathfrak{p}}$, we will be using the same notation to refer to the inertia subgroup of $D_\mathfrak{p}\subseteq \Gal_k$. This is in an obvious effort to avoid double subscripts like $I_{k_\mathfrak{p}}$ when possible.

Finally, as is used in \cite{smith2021ramificationdivisionfieldssporadic}, we will be extending the $p$-adic valuation $$\nu_p: \bar{\Q}_p\to \Q,\qquad \nu_p(p) = 1,$$ to ensure smooth transition between taking valuations of elements in $p$-adic number field with varying ramification indices.

\subsubsection{Galois Representations} The notation we will use for Galois representations is not quite as standard. We will be defining Galois representations with \emph{base dependence}, meaning that if we are working with an elliptic curve $E$ defined over a field $k$ and then take the change of base $E_K := E\times_{\Spec k}\Spec K$ for some extension $K/k$, we will define $$\rho_{E_K} := \rho_E|_{\Gal_K}$$ and fix the natural inclusion $\im\rho_{E_K}\hookrightarrow \im\rho_E$. 

Combining this with our aforementioned notation for local fields, given $E/k$ for some number field $k$, we will use $E_\mathfrak{p} := E\times_{\Spec k}\Spec k_\mathfrak{p}$, and therefore identify $\im\rho_{E_\mathfrak{p}}$ with $\rho_E(D_\mathfrak{p})\subseteq \im\rho_E$.

\subsubsection{Modular Curves}
We will have an entire background section dedicated to the construction and beauty of modular curves later in \Cref{Modular Curves Background}. For now, we will associate to any open subgroup $G\subseteq \GL(2,\widehat{\Z})$ with $\det G = \widehat{\Z}^\times$ and $-I\in G$ a smooth projective curve $X_G/\Q$ paired with a non-constant morphism $\pi_G: X_G\to \mathbf{P}_\Q^1$ known as the $j$-map. We will also on occasion refer to the affine curve $Y_G := X_G\setminus \pi_G^{-1}(\infty)$. 

The $j$-map map then has the nice property that, for any field $k$, there an elliptic curve $E/k$ with $j_E\ne 0,1728$ and $\im\rho_E\subseteq G$ if and only if there exists some $x\in X_G(k)$ with $\pi_k(x) = j_E$. This $j$-map is induced by an inclusion of function fields $\Q(j)\subseteq \Q(X_G)$, so when we have an inclusion $H\subseteq G\subseteq \GL(2,\widehat{\Z})$, $j$-map $\pi_H: X_H\to \mathbf{P}^1_\Q$ is equivalent to the compositum of $\pi: X_H\to X_G$ and $\pi_G: X_G\to \mathbf{P}_\Q^1$, where $\pi: X_H\to X_G$ is induced by the inclusion of function fields $\Q(X_G)\subseteq \Q(X_H)$ and has $\deg\pi = [G:H]$.

\subsection{Cartan Subgroups} The definition of Cartan subgroups mod-$n$ is fluid in the literature, so we follow the constructions in \cite[Sections 2 and 12]{Rouse_2022}, which are in agreement with those used by \cite{lmfdb}. For the sake of brevity, we only supply the definitions relevant to us, and encourage the reader to take a look at \cite[Sections 2 and 12]{Rouse_2022} for more in depth dialogue. 

Given an imaginary quadratic order $\mathcal{O}$, let $C_\mathcal{O} := \varprojlim (\mathcal{O}/N\mathcal{O})^\times$. Then, under an appropriate choice of $\delta,\phi$, and $\omega$ (see \cite[Section 12]{Rouse_2022}), we get an embedding $$C_\mathcal{O}\hookrightarrow \GL(2,\widehat{\Z}),\qquad a+b\omega \mapsto \begin{pmatrix}
    a+b\phi & b\\ \delta b & a
\end{pmatrix}.$$ We therefore understand $C_\mathcal{O}$ to be equivalently a subgroup of $\GL(2,\widehat{\Z})$ isomorphic to $\mathcal{O}^\times$.

\begin{defn}
    Given an imaginary quadratic order $\mathcal{O}$ with associated values $\delta$ and $\phi$, we define the \emph{Adelic Cartan subgroup} associated to $\mathcal{O}$ to be $$C_\mathcal{O} := \left\{\begin{pmatrix}
    a+b\phi & b\\ \delta b & a
\end{pmatrix}:a,b\in \widehat{\Z} : a^2+ab\phi - \delta b^2\in \widehat{\Z}^\times\right\}\subseteq \GL(2,\widehat{\Z}).$$ We then define the \emph{normalizer of the Adelic Cartan subgroup} associated to $\mathcal{O}$ to be $$\mathcal{N}_\mathcal{O} := \left\langle C_\mathcal{O},\begin{pmatrix}
    -1 & 0\\ \phi & 1
\end{pmatrix}\right\rangle.$$
\end{defn}
\begin{warn}
    $\mathcal{N}_\mathcal{O}$ is \emph{not} in general the normalizer of $C_\mathcal{O}$ in the group theoretic way. It is not even the normalizer when reduced modulo $N$ unless $N$ is a prime power.
\end{warn}
\begin{defn}
Given a natural number $N$, we say that $C_\mathcal{O}$ is \emph{split} at $N$ if $\mathcal{O}$ splits at every prime $p\mid N$. Similarly, we say that $C_\mathcal{O}$ is \emph{non-split} at $N$ if $\mathcal{O}$ is inert at every prime $p\mid N$.
\end{defn}

    Given a natural number $N$, when $C_\mathcal{O}$ is non-split at $N$, we use $C_\mathrm{ns}(N)$ to refer to its reduction modulo $N$ with $C_\mathrm{ns}^+(N)$ being the reduction of $\mathcal{N}_\mathcal{O}$ modulo $N$. Similarly, if $C_\mathcal{O}$ is non-split at $N$, we use $C_\mathrm{sp}(N)$ and $C_\mathrm{sp}^+(N)$ to denote the reductions modulo $N$ of $C_\mathcal{O}$ and $\mathcal{N}_\mathcal{O}$, respectively.

\begin{warn}
    Through this construction, we emphatically \emph{do not} get that $C_\mathrm{ns}^+(nm) \cong C_\mathrm{ns}^+(n)\times C_\mathrm{ns}^+(m)$ for $n,m$ relatively prime. In fact, this never holds in any non-trivial case, since $C_\mathrm{ns}(nm)\subseteq C_\mathrm{ns}^+(nm)$ is an index $2$ abelian subgroup, while $C_\mathrm{ns}^+(n)\times C_\mathrm{ns}^+(m)$ has no such subgroup. Nor do we get the analogue with the split Cartan subgroups.
\end{warn}

The choice of $\mathcal{O}$ with the necessary ramification properties at all $p\mid N$ only affects the reduction modulo $N$ by conjugation, so in particular, when viewing $C_\mathrm{sp}^+(N)$ and $C_\mathrm{ns}^+(N)$ only up to conjugacy, we can think of them as being independent of $\mathcal{O}$.

We now supply an equivalent definition of $C_\mathrm{ns}^+(p^n)$, which one can check agrees with our construction above:
\begin{defn}\label{nonsplitdef}
    When $p>2$, we define
    $$C_\mathrm{ns}(p^n) = \left\{\begin{pmatrix}
        a & b\\ 
        \varepsilon b & a
    \end{pmatrix}:a,b\in \Z/p^n\Z,\ a^2-\varepsilon b^2\in (\Z/p^n\Z)^\times\right\},\quad C_\mathrm{ns}^+(p^n) = \left\langle C_\mathrm{ns}(p^n),\begin{pmatrix}
        -1 & 0\\ 0 & 1
    \end{pmatrix}\right\rangle,$$ and for $p = 2$, we define $$C_\mathrm{ns}(2^n) = \left\{\begin{pmatrix}
        a+b & b\\ 
        -b & a
    \end{pmatrix}:a,b\in \Z/2^n\Z,\ a^2+ab+ b^2\in (\Z/2^n\Z)^\times\right\},\quad C_\mathrm{ns}^+(2^n) = \left\langle C_\mathrm{ns}(2^n),\begin{pmatrix}
        -1 & 0\\ 1 & 1
    \end{pmatrix}\right\rangle.$$
\end{defn}
Finally, we supply some nice properties of $C_\mathrm{ns}^+(p)$ that we will utilize often:
\begin{prop}[{\cite[Remark 2.3]{bisatt2026explicitpadichodgetheory}}]\label{eigenvalue thm}
    Given a prime $p\ge 3$, we have the following:\begin{enumerate}
        \item Given $x\in C_\mathrm{ns}^+(p)\setminus C_\mathrm{ns}(p)$, $x$ has order a divisor of $2(p-1)$;
        \item The eigenvalues of any $x\in C_\mathrm{ns}(p)$ are $\lambda,\lambda^p$ for some $\lambda\in \F_{p^2}^\times$;
        \item The eigenvalues of any $x\in C_\mathrm{ns}^+(p)\setminus C_\mathrm{ns}(p)$ are $\pm \lambda$ for some $\lambda\in \F_{p^2}^\times$.
    \end{enumerate}
\end{prop}

\subsection{Néron Models and Néron-Ogg Shafarevich}

Two key results on elliptic curves over $p$-adic number fields which are incredibly powerful when used in tandem are the Néron-Ogg Shafarevich criterion and the classification of Néron models for elliptic curves over Henselian fields. 

For more details on the construction of Néron models, see \cite[Chapter IV]{AdvAEC}, but the idea is that given an elliptic curve $E/K_\mathfrak{p}$, one can construct a unique arithmetic surface $\mathcal{E}\to \Spec \mathcal{O}_{K_\mathfrak{p}}$ whose generic fiber is a minimal model for $E$ by blowing up singularities in the generic fiber. Then, every such arithmetic surface fits into a specific category known as its Kodaira type, where all models in the same Kodaira type share certain arithmetic properties, including valuation of the discriminant and reduction of the $j$-invariant modulo $\mathfrak{p}$.

In tandem with this, the Néron-Ogg Shafarevich criterion says the following:

\begin{prop}[\cite{Neron, Ogg}]
    For any $E/K_\mathfrak{p}$ with $j_E\in \mathcal{O}_{K_\mathfrak{p}}$ (equivalently, $E$ has potential good reduction at $\mathfrak{p}$), the minimal extension of $K_\mathfrak{p}^{nr}$ over which $E$ achieves good reduction is precisely $K_\mathfrak{p}^{nr}(E[m])$ for any $m>2$ prime to $p$.
\end{prop} 
\begin{cor}
    For any $E/K_\mathfrak{p}$ with potential good reduction and any $m>2$ prime to $p$, $$\rho_{E,m}(I_\mathfrak{p})\hookrightarrow \SL(2,\F_p)\cap \im\rho_{E,p}.$$
\end{cor}

Since this is clearly invariant under choice of $m$ prime to $p$, we define $\Phi_\mathfrak{p} := \Gal(K_\mathfrak{p}^{nr}(E[m])/K_\mathfrak{p}^{nr})$, and $e_\mathfrak{p} := |\Phi_\mathfrak{p}|$.

Combining these, together with the work of Serre \cite{serre1972}, we get the following:
\begin{thm}
    Let $E/\Q_p$ be an elliptic curve with potential good reduction. When $p>3$, the Néron model $\mathcal{E}\to \Z_p$ falls into one of the following categories distinguished by Kodaira type:
    \begin{center}
        \begin{tabular}{|c|c|c|c|c|}
        \hline
           Kodaira Type & $I_0\backslash I_0^*$ & $II \backslash II^*$ & $III\backslash III^*$ & $IV\backslash IV^*$\\
            \hline
            $\nu_p(\Delta_{\mathcal{E}_\eta})$ & $0\backslash 6$ & $2\backslash 10$ & $3\backslash 9$ & $4\backslash 8$\\
            $j_{\mathcal{E}_s}$ & $-$ & $0$ & $1728$ & $0$\\
            \hline
        \end{tabular}
    \end{center}
    
    Additionally, we have the following:\begin{enumerate}
        \item If $E$ has potential ordinary reduction and $p>3$, then $\Phi_p$ is a cyclic group of order dividing $p-1$;
        \item If $E$ has potential supersingular reduction and $p>3$, then $\Phi_p$ is a cyclic group of order dividing $p+1$;
        \item $\Phi_3$ is either cyclic of order $2,3,4,6$, or is isomorphic to the non-abelian semi-direct product $C_3\rtimes C_4$;
        \item $\Phi_2\hookrightarrow \SL(2,\F_3)$.
    \end{enumerate}
    When $p>3$, $e_p = \frac{12}{\gcd(12,\nu_p(\Delta_{E}))}$, while for $p = 2,3$, we only get that $e_p\cdot \nu_p(\Delta_{E})\equiv 0\pmod{12}$. 
\end{thm}
\begin{proof}
    The table is a partial recreation of \cite[Table IV.9.4.1]{AdvAEC}, and the remainder of the statement follows from interpreting the table together with \cite[Section 5.6]{serre1972} and congruences of supersingular and ordinary $j$-invariants classified in \cite[Theorem V.4.1]{AEC}.
\end{proof}

In fact, we can do even better and say precisely how such elliptic curves achieve good reduction in most cases:
\begin{lem}\label{twisting lemma}
    Let $E/\Q_p$ be an elliptic curve with potential good reduction and $p>3$, and let $e := e_p$. Then, if we let $m := \frac{\nu_p(\Delta_{E})}{\gcd(12,\nu_p(\Delta_{E}))},$ under a change of base to any $K_\mathfrak{p}/\Q_p$ with $e(K_\mathfrak{p}/\Q_p) = e$, then for any uniformizer $\pi\in \mathfrak{p}\mathcal{O}_{K_\mathfrak{p}}$, we get that the quadratic twist $E^{(\alpha)}/K_\mathfrak{p}$ with $\alpha := \left(\frac{1}{\pi^m}\right)^2$ has good reduction.
\end{lem}
\begin{proof}
    Given $E: y^2 = x^3+ax+b$ in minimal form, twisting by $\alpha$ yields $E^{(\alpha)}: y^2 = x^3+a\alpha^2 x+b\alpha^3$ with $\nu_p(\Delta_{E^{(\alpha)}}) = \nu_p(\Delta_{E}) + 6\nu_p(\alpha)$, where $\nu_p(\alpha) = -\frac{2m}{e} = -\frac{\nu_p(\Delta_{E})}{6}$. In particular, $\Delta_{E^{(\alpha)}}$ is a unit in $\mathcal{O}_{K_\mathfrak{p}}$, so it suffices to check that $E^{(\alpha)}$ is an integral model.
    
    Since $j_E$ is integral, $$0\le \nu_p(j_E) = 3\nu_p(a) - \nu_p(\Delta_{E})\le 3\nu_p(a) - \min\{3\nu_p(a),2\nu_p(b)\},$$ with equality on the right unless $3\nu_p(a)=2\nu_p(b)$, but strict inequality would then force $\nu_p(j_E)< 0$. Thus, $\nu_p(\Delta_{E}) \le 3\nu_p(a),2\nu_p(b)$. Using this, we get that $$\nu_p(a\alpha^2) = \nu_p(a)+2\nu_p(\alpha) = \nu_p(a) - \frac{\nu_p(\Delta_{E})}{3}\ge 0,$$ and $$\nu_p\left(b\alpha^3\right) = \nu_p(b) + 3\nu_p(\alpha) = \nu_p(b) - \frac{\nu_p(\Delta_{E})}{2}\ge 0,$$ so our model is integral, as desired.
\end{proof}

\begin{notn}
    From now on, if $E/\Q_p$ is an elliptic curve with potential good reduction and $p\ge 5$, we will assume the following:\begin{enumerate}
        \item $E$ is in integral short Weierstrass form with $\nu_p(\Delta_E)$ minimal;
        \item $K_\mathfrak{p} := \Q_p^{nr}(T_\ell(E))$ for some $\ell\ne p$;
        \item $\alpha\in K_\mathfrak{p}$ is chosen so that $E^{(\alpha)}/K_\mathfrak{p}$ has good reduction;
        \item $E_\mathfrak{p} := E^{(\alpha)}/K_\mathfrak{p}$.
    \end{enumerate}
\end{notn}

\section{The Normalizer of the Non-Split Cartan}\label{normalizer section}

In this section, our ultimate goal is to prove the following theorem, which will serve as our catch-all result for much of \Cref{fib prod} and \Cref{deg 2}:
\begin{thm}\label{master thm}
    Given $E/\Q$, if $\rho_{E,p}(D_p) \subseteq C_\mathrm{ns}^+(p)$ for some $p\ge 5$, we have the following:
    \begin{enumerate}
        \item $E$ has potential good reduction at all $\ell\not\equiv \pm1\pmod{p}$;
        \item If $p\ne 7$, then $E$ has potential supersingular reduction at $p$;
        \item If we further assume that $E$ has potential supersingular reduction at $p$, then we get one of the following:
        \begin{enumerate}
            \item $\rho_{E,p}(I_p) = C_\mathrm{ns}(p)$ and $\rho_{E,p}(D_p) = C_\mathrm{ns}^+(p)$;
            \item $\rho_{E,p}(I_p)$ is the unique index $3$ subgroup of $C_\mathrm{ns}(p)$ and $\rho_{E,p}(D_p)$ contains the unique index $3$ subgroup of $C_\mathrm{ns}^+(p)$ with full determinant;
            \item $p = 5$ and, under a specific choice of basis, $\rho_{E,5}(I_5)$ is generated by $\begin{pmatrix}
                0 & 4\\ 3 & 0
            \end{pmatrix}\notin C_\mathrm{ns}(5)$, and $\rho_{E,5}(D_5)$ is the unique index $3$ subgroup of $C_\mathrm{ns}^+(5)$.
        \end{enumerate}
        If $p\equiv 1\pmod{3}$, then we are necessarily in the case of (a).
        \end{enumerate}

        Finally, if in addition we have that $\im\rho_{E,p}\subseteq C_\mathrm{ns}^+(p)$, then $K:=\Q(E[p])^{C_\mathrm{ns}(p)}$ is imaginary quadratic with $K\nsubseteq \Q_p$. Specifically, if we are in case (c) above, then $K$ is totally ramified at $5$ and $K_\mathfrak{p} = \Q_5(\sqrt{10})$. Otherwise, $\rho_{E,p}(I_p)\subseteq C_\mathrm{ns}(p)$ in which case $K$ is inert at $p$, so $K_\mathfrak{p} = \Q_p(\sqrt{\varepsilon})$ for any quadratic non-residue $\varepsilon$ modulo $p$.
\end{thm}

\begin{warn}
    The $p =5$ case is quite delicate. While all index $6$ subgroups of $C_\mathrm{ns}^+(5)$ which have full determinant are conjugate in $\GL(2,\F_5)$, the same \emph{cannot} be said over $C_\mathrm{ns}^+(5)$. In particular, one subgroup is contained in $C_\mathrm{ns}(5)$ (and hence, is normal in $C_\mathrm{ns}^+(5)$) and one is not. We are carefully picking a basis (specifically, the one given in \Cref{nonsplitdef} with $\varepsilon :=2$) so that $\begin{pmatrix}
        0 & 4\\ 3 & 0
    \end{pmatrix}$ is \emph{not} contained in $C_\mathrm{ns}(5)$, but is contained in $C_\mathrm{ns}^+(5)$. 
\end{warn}

Before getting to the proof of this result, we also supply the following proposition which demonstrates how this result shines through in the global picture:
\begin{prop}[{\cite[Theorem 1.5]{furio2026effectiveboundsadelicgalois}}]
    If $E/\Q$ is non-CM with $\im\rho_{E,p}\subseteq C_\mathrm{ns}^+(p)$ for some prime $p\ge 5$. Then, either $\im\rho_{E,p} = C_\mathrm{ns}^+(p)$ or $p = 5$ and $\im\rho_{E,5}$ is the unique index $3$ subgroup of $C_\mathrm{ns}^+(5)$.
\end{prop}

We will break the proof of this theorem into three subsections, with \Cref{subsect 1} being the proof of (1) and (2), \Cref{subsect 2} being the proof of (3), and \Cref{subsect 3} being the proof of the final paragraph.

\subsection{Potential Supersingular Reduction}\label{subsect 1}

Serre \cite{serre1972} proved that if an elliptic curve $E_\mathfrak{p}/K_\mathfrak{p}$ has good ordinary reduction or split multiplicative reduction, then its mod-$p$ image contains $D^e := \left\{\begin{pmatrix}
    x^e & 0\\ 0 & 1
\end{pmatrix}:x\in \F_p^\times\right\}$ where $e := e(K_\mathfrak{p}/\Q_p)$. Using this, Lemos \cite[Proposition 2.2]{lemos2017serresuniformityconjectureelliptic} provides us with the first statement of the theorem verbatim using the existence of a Tate curve \cite[Chapter V]{AdvAEC}.

Ejder \cite[Proposition 3.1]{isolatedpoints} proves (2) in the case where $p\ne 5,13$, but we supply an analogous proof of this case for context, and then improve the result to include $p = 5,13$.

By (1), we can assume $E/\Q$ has potential good reduction at $p$. Thus, since the $\F_p$-valued eigenvalues for $x\in C_\mathrm{ns}^+(p)$ are of the form $\pm\lambda$, $D^e\nsubseteq C_\mathrm{ns}^+(p)$ unless $\frac{p-1}{e}\le2$.

Now, suppose $E/\Q_p$ has potential ordinary reduction. When $p>13$, since $e_p\le 6$ is a divisor of $p-1$, $\frac{p-1}{\gcd(e_p,p-1)} = \frac{p-1}{e_p}>2$, so we conclude $\im\rho_{E,p}\nsubseteq C_\mathrm{ns}^+(p)$. Similarly, when $p = 11$, $e_p \in \{1,2\}$, so $\frac{p-1}{e_p}>2$, leading us to the same conclusion.

Thus it suffices to check when $p = 5,13$. In order to prove these two cases, we supply the following lemma:

\begin{lem}\label{reducible}
    Let $E/\Q_p$ have potential ordinary reduction and $p\ge 5$. Then, $\im\rho_{E,p}$ is reducible as a $2$-dimensional representation over $\F_p$.
\end{lem}
\begin{proof}
    Assuming $E/\Q_p$ to be in minimal short Weierstrass form, let $E_{\mathfrak{p}}/K_\mathfrak{p}$ be the appropriate quadratic twist by $\alpha\in K_\mathfrak{p}$ of $E$ with good reduction. Then, recall that the identification with the a formal group of height 1 (see \cite[Chapter IV]{AEC}) tells us that $X[p] := \{P\in E_{\mathfrak{p}}[p] : \nu_p(x(P))<0\}\cup \{\mathcal{O}\}= \ker(E_{\mathfrak{p}}[p]\to \widetilde{E}_\mathfrak{p}[p])$ is a $\Gal_{K_\mathfrak{p}}$-stable subgroup of order $p$, since $p$-adic valuations are Galois stable. However, by the definition of quadratic twisting, this makes the corresponding subgroup in $E[p]$ precisely all points whose $x$-coordinates have $p$-adic valuation less than $\nu_p(\alpha)$, together with $\mathcal{O}$. Since this is then a $\Gal_{\Q_p}$-stable subgroup of $E[p]$ of order $p$, we conclude that $\im\rho_{E,p}$ is reducible.
\end{proof}
In order to use this result, we supply the following fundamental result of the theory of representations of finite groups:\begin{prop}[\cite{Maschke1898}]
    Given a finite group $G$ and a field $k$ with $\mathrm{char}(k)$ not dividing the order of $G$, any representation of $G$ over $k$ is decomposable into a direct sum of irreducible representations.
\end{prop}
\begin{thm}\label{supersingular}
    Given $E/\Q_p$ with $\im\rho_{E,p}\subseteq C_\mathrm{ns}^+(p)$, $E$ has potential supersingular reduction unless $p = 2,3,7$.
\end{thm}
\begin{proof}
    Assume towards contradiction there exists $E/\Q_p$ with potential ordinary reduction and $\im\rho_{E,p}\subseteq C_\mathrm{ns}^+(p)$ when $p = 5$ or $p = 13$.

    Let $G := \Gal(\Q_p(E[p])/\Q_p)$, and define $\widehat{\rho}_{E,p}: G\to \GL(2,\F_p)$ in the natural way. Then, since $p$ does not divide $|G|$ and $\im\widehat{\rho}_{E,p}$ is reducible by \Cref{reducible}, we conclude that $\im\widehat{\rho}_{E,p}$ is diagonalizable over $\GL(2,\F_p)$ by the previous result from Maschke \cite{Maschke1898}, meaning that every element has eigenvalues in $\F_p^\times$. However, by \Cref{eigenvalue thm}, the only such elements in $C_\mathrm{ns}^+(p)$ have eigenvalues $\pm \lambda$ for $\lambda\in \F_p^\times$. Since $5$ and $13$ are both congruent to $1$ modulo $4$, $-1$ is a square modulo $p$, forcing $\det \widehat{\rho}_{E,p}(\sigma) = -\lambda^2$ to be a square mod-$p$. However, the Weil pairing ensures that $\im\widehat{\rho}_{E,p}$ has surjective determinant in $\F_p^\times$, so this is a contradiction.
\end{proof}
\begin{rem}
    It is important to note here that the restriction to $p\ne 2,3,7$ is in fact necessary, even when working with images of elliptic curves over $\Q$. Contradictions can be found at any odd rational integer $j$-invariant for $p = 2$, $j = 64$ for $p = 3$, and $j = 16807000$ for $p = 7$.
\end{rem}

This completes the proof of the first two statements of \Cref{master thm}.

\subsection{Ramification}\label{subsect 2}
When $E/\Q_p$ has good supersingular reduction, Serre \cite{serre1972} used the identification of $E$ with a formal group law $\widehat{E}/\Z_p$ and the theory of newton polygons to give the ramification index of the $p$-division field. This method was then later expanded upon by Lozano-Robledo \cite{lozano-robledo-supersingular} and then again by Smith \cite{smith2021ramificationdivisionfieldssporadic} to include the $p^n$-division field for any elliptic curve $E/\Q_p$ with potential supersingular reduction. A key distinction that comes up when working with elliptic curves that require ramification in the base field to achieve supersingular reduction is the potential existence of a subgroup Smith calls a "canonical subgroup." While the theory of Newton polygons gives us a very nice classification of the $p$-adic valuations of the non-trivial roots to the multiplication-by-$p$ map associated to the formal group law $\widehat{E}/\Z_p$, when $E$ can only be identified with a formal group law over a ramified extension of $\Q_p$, there is the possibility that not all primitive roots of the multiplication-by-$p$ map share the same $p$-adic valuation. Specifically, Smith proves the following:
\begin{prop}[{\cite[Theorem 4.4, and Corollaries 4.5 - 4.6]{smith2021ramificationdivisionfieldssporadic}}]
    Given an extension $K_\mathfrak{p}/\Q_p^{nr}$, let $E/K$ be an elliptic curve with good supersingular reduction, where $K_\mathfrak{p}/\Q_p^{nr}$ has degree $e:=[K_\mathfrak{p}:\Q_p^{nr}] \le p(p+1)$. Let $\mu$ be the valuation of the coefficient of $X^{p}$ in $[p] \in \mathcal{O}_{K_\mathfrak{p}}[[X]]$\footnote{Equivalently, that of the coefficient of $X^{(p^2-p)/2}$ in $\Psi_p\in \mathcal{O}_{K_\mathfrak{p}}[X]$.}.
    
    If $\mu \ge \frac{p}{p+1}$, then every primitive $p^n$-torsion point $P\in E[p^n]$ satisfies $$\nu_p(\widehat{P}) = \frac{1}{p^{2n}-p^{2n-2}}.$$ Otherwise, $\frac{1}{[K_\mathfrak{p}:\Q_p^{nr}]}\le \mu<\frac{p}{p+1}$ and there is a canonical subgroup $C_{\mathrm{can}}\subset E[p]$ made up of points $P$ satisfying $$\nu_p(\widehat{P}) = \frac{1-\mu}{p-1}$$ along with $\mathcal{O}\in C_{\mathrm{can}}$. Then, any primitive $P_n\in E[p^n]$ lying above $C_{\mathrm{can}}$, we get $$\nu_p(\widehat{P}_n) = \frac{1}{p^2}\nu_p([p](\widehat{P}_n)) = \frac{1-\mu}{p^{2n-2}(p-1)},$$ and any primitive $Q\in E[p^n]$ not lying above $C_{\mathrm{can}}$ has $$\nu_p(\widehat{Q}) = \frac{1}{p^2}\nu_p([p](\widehat{Q})) = \frac{\mu}{p^{2n-2}(p^2-p)}.$$
\end{prop}

The idea behind our proof of (3) in \Cref{master thm} is to use this result of Smith \cite{smith2021ramificationdivisionfieldssporadic} to prove that the $p$-division field of $E$ requires substantial enough ramification to force the hypothesis.

\begin{lem}
    If $E/\Q_p$ has potential supersingular reduction and $p\ge 5$ and $E_\mathfrak{p}[p]$ has a canonical subgroup, then $\im\rho_{E,p}\nsubseteq C_\mathrm{ns}^+(p)$.
\end{lem}
\begin{proof}
    Since $p\ge 5$, $e_p \mid (p+1)$, so the hypotheses from Smith \cite{smith2021ramificationdivisionfieldssporadic} apply. Furthermore, since $E_\mathfrak{p}[p]$ has a canonical subgroup, $\frac{1}{e_p}\le \mu < \frac{p}{p+1}$, where we can write $\mu := \frac{a}{b}$ in reduced form with $b\mid e_p$ since $\mu$ is the valuation of an element in $K_\mathfrak{p}$. Then, if $p\mid a$, we would get that $\mu =\frac{a}{b} \ge \frac{p}{b}\ge \frac{p}{e_p} \ge \frac{p}{p+1}$, contradicting $\mu < \frac{p}{p+1}$. Thus, $p\nmid a$, so for any $Q\in E_\mathfrak{p}[p]$ not in $C_\mathrm{can}$, $$\nu_p(\widehat{Q}) = \frac{\mu}{p(p-1)} = \frac{a}{bp(p-1)},$$ which necessarily has denominator a multiple of $p$ since $p\nmid a$. From this we conclude that the $p$-division field of $E_\mathfrak{p}[p]$ has wild ramification, but $|C_\mathrm{ns}^+(p)|$ is prime-to-$p$, so $\im\rho_{E,p}\nsubseteq C_\mathrm{ns}^+(p)$, as desired.
\end{proof}
\begin{lem}
    If $E/\Q_p$ has potential supersingular reduction and $p\ge 5$ with $\im\rho_{E,p}\subseteq C_\mathrm{ns}^+(p)$, then either $E$ or its quadratic twist $E^{(p)}/\Q_p$ has a $p$-division field with ramification index $p^2-1$ or $\frac{p^2-1}{3}$, with the latter only possible when $p\equiv -1\pmod{3}$.
\end{lem}
\begin{proof}
    If $2\mid e_p$, then redefine $E := E^{(p)}$, so that $e_p\in \{1,2,3\}$. By our previous result, we conclude $E_\mathfrak{p}[p]$ does not have a canonical subgroup. Thus, any non-trivial $\widehat{P}\in \widehat{E}_\mathfrak{p}[p]$ has $$\nu_p(\widehat{P}) = \frac{1}{p^2-1}.$$ Now, recall that the identification between $E_\mathfrak{p}[p]$ and $\widehat{E}_\mathfrak{p}[p]$ is given by the isomorphism $(x,y)\mapsto -\frac{x}{y}$. In particular, given $P:=(x,y)\in E_\mathfrak{p}[p]$ non-trivial, $$\nu_p(x) - \nu_p(y) = \frac{1}{p^2-1},$$ where both $x$ and $y$ have negative $p$-adic valuation, forcing $$\nu_p(y) = \frac{3}{2}\nu_p(x).$$ Thus, $$\nu_p(x) - \nu_p(y) = -\frac{1}{2}\nu_p(x) = -\frac{1}{3}\nu_p(y) = \frac{1}{p^2-1}.$$ Now, consider the corresponding point $\tilde{P}:=(\alpha x, \alpha^{3/2}y)\in E[p]$, where $\alpha\in K_\mathfrak{p}$ is chosen appropriately. Then, since $\nu_p(\alpha) = -\frac{\nu_p(\Delta_E)}{6}$, we get that $$\frac{1}{p^2-1}= -\frac{1}{2}\nu_p(x) = -\frac{1}{2}\left(\nu_p(x(\tilde{P})) -\nu_p(\alpha)\right) = -\frac{1}{2}\nu_p(x(\tilde{P})) - \frac{\nu_p(\Delta_E)}{12},$$ so in particular, $$-\frac{1}{2}\nu_p(x(\tilde{P})) = \frac{1}{p^2-1} + \frac{\nu_p(\Delta_E)}{12}.$$

Since $\frac{x(\tilde{P})}{y(\tilde{P})}\in \Q_p(E[p])$ has valuation $-\frac{1}{2}\nu_p(x(\tilde{P}))$, we conclude that $[\Q_p^{nr}(E[p]):\Q_p^{nr}]$ is a multiple of the denominator of $-\frac{1}{2}\nu_p(x(\tilde{P}))$ in reduced form.

Now, recall that the classification of Néron and Kodaira shows that the denominator of $\varepsilon_E := \frac{\nu_p(\Delta_E)}{6}$ divides $e_p$ which divides $p+1$. In particular, $p+1$ divides $\varepsilon_E(p^2-1)$. Applying this to $$-\frac{1}{2}\nu_p(x(\tilde{P})) = \frac{1+\varepsilon_E(p^2-1)}{p^2-1}$$ gives $2\nmid \gcd(1+\varepsilon_E(p^2-1),p^2-1)$, so in particular, the $2$-adic valuation of the denominator for $-\frac{1}{2}\nu_p(x(\tilde{P}))$ in least terms is precisely $\nu_2(p^2-1)$. 

Now, returning to the $p$-division field of $E/\Q_p$, since $$\frac{p^2-1}{e_p} = [K_\mathfrak{p}(E_\mathfrak{p}[p]):K_\mathfrak{p}] = [K_\mathfrak{p}(E[p]):K_\mathfrak{p}]\le [\Q_p^{nr}(E[p]):\Q_p^{nr}],$$ and $[\Q_p^{nr}(E[p]):\Q_p^{nr}]$ divides $p^2-1$ since $\im\rho_{E,p}\subseteq C_\mathrm{ns}^+(p)$ and the image of inertia is cyclic, and $[\Q_p^{nr}(E[p]):\Q_p^{nr}]$ is a multiple of the denominator of $-\frac{1}{2}\nu_p(x(\tilde{P}))$ in reduced form, we conclude that $$[\Q_p^{nr}(E[p]):\Q_p^{nr}] = \frac{p^2-1}{d}$$ for some $d\le e_p$ with $2\nmid d$. However, since $e_p\in \{1,2,3\}$, this leaves us with only $d = 1,3$, with $d = 3$ only possible when $p\equiv -1\pmod{3}$ since that is necessary to have $e_p = 3$. This completes the proof.
\end{proof}
\begin{cor}
    The statement above can be strengthened to the following: if $E/\Q_p$ has potential supersingular reduction and $p\ge 5$ with $\im\rho_{E,p}\subseteq C_\mathrm{ns}^+(p)$, then the $p$ division field of $E$ has ramification index $p^2-1$ or $\frac{p^2-1}{3}$. In particular, no twisting is necessary.
\end{cor}
\begin{proof}
    Without loss of generality, suppose $E/\Q_p$ has $2\mid e_p$, since otherwise our previous result applies. The only time our choice of $E^{(p)}$ as opposed to $E$ had any effect on the proof was in the final step when we required $e_p\in \{1,2,3\}$. Otherwise, we would have $e_p\in \{1,2,3,4,6\}$, where the only $d$ value which is prime to $2$ less than $e_p$ is $5$ when $e_p = 6$. 
    
    Assume towards contradiction $d = 5$, so $[\Q_p^{nr}(E[p]):\Q_p^{nr}] = \frac{p^2-1}{5}$. Then, since $\Q_p^{nr}(\sqrt{p})(E[p]) = \Q_p^{nr}(\sqrt{p})(E^{(p)}[p])$, the orders of $\im\rho_{E,p}$ and $\im\rho_{E^{(p)},p}$ differ by at most a factor of $2$. However, this means that $d\ne 5$, since we just showed that $[\Q_p^{nr}(E[p]):\Q_p^{nr}]$ is either $p^2-1$ or $\frac{p^2-1}{3}$, neither of which differ from $\frac{p^2-1}{5}$ by a factor of $2$.
\end{proof}

Thus, the image of inertia is cyclic of order either $p^2-1$ or $\frac{p^2-1}{3}$, with the latter only possible when $p\equiv -1\pmod{3}$. Then, by \Cref{eigenvalue thm}, any $x\in C_\mathrm{ns}^+(p)\setminus C_\mathrm{ns}(p)$ has order a divisor of $2(p-1)$. Thus, when $[\Q_p^{nr}(E[p]):\Q_p^{nr}] = p^2-1$ or $2(p-1) < \frac{p^2-1}{3}$, $\rho_{E,p}(I_p)\subseteq C_\mathrm{ns}(p)$. Finally, to see that $\rho_{E,p}(I_p)\subsetneq \rho_{E,p}(D_p)$, we supply the following, which proves that no totally ramified Galois extension of $\Q_p$ of degree $\frac{p^2-1}{3}$ exists when $p\ge 5$:
\begin{lem}\label{kummer}
    Given a finite extension $K_\mathfrak{p}/\Q_p$ suppose $L_\mathfrak{P}$ a Galois totally tamely ramified extension of $K_\mathfrak{p}$. Then, $[L_\mathfrak{P}:K_\mathfrak{p}]$ is a divisor of $p^r(p^f-1)$, where $f := f(K_\mathfrak{p}/\Q_p)$ and $r$ is the largest integer with $\zeta_{p^r}\in K_\mathfrak{p}$.
\end{lem}
\begin{proof}
    It is a standard fact in the literature that totally tamely ramified extensions of $K_\mathfrak{p}$ are Kummer. Hence, since the group of roots of unity in $K_\mathfrak{p}$, denoted $\mu(K_\mathfrak{p})$, is isomorphic to $\mu_{p^f-1}\times \mu_{p^r}$, we conclude that $[L_\mathfrak{P}:K_\mathfrak{p}]$ must divide $|\mu(K_\mathfrak{p})| = p^r(p^f-1)$.
\end{proof}
\begin{cor}
    If $K_\mathfrak{p}/\Q_p$ is Galois totally tamely ramified, then $[K_\mathfrak{p}:\Q_p]$ is a divisor of $p-1$.
\end{cor}

This only leaves us with the case of $p = 5$ when $[\Q_5^{nr}(E[5]):\Q_5^{nr}] = 8$. In this case, the image of inertia is cyclic and the only cyclic order $8$ subgroups of $C_\mathrm{ns}^+(5)$ are either the index $3$ subgroup of $C_\mathrm{ns}(5)$ or the subgroup generated by $\begin{pmatrix}
    0 & 4\\3 & 0
\end{pmatrix}\notin C_\mathrm{ns}(5)$. In the former case, we conclude that case 3(b) in \Cref{master thm} holds. Otherwise, we are in the case of (3)(c). 

By the previous corollary, no Galois totally ramified degree $8$ extensions of $\Q_5$ exist, so we therefore conclude that $\rho_{E,5}(I_5)\subsetneq \rho_{E,5}(D_5)$. Furthermore, the above inclusion is normal, and the normalizer of the subgroup generated by $\begin{pmatrix}
    0 & 4\\ 3 & 0
\end{pmatrix}$ inside $C_\mathrm{ns}^+(5)$ is precisely the group generated by $\begin{pmatrix}
    0 & 4\\ 3 & 0
\end{pmatrix}$ and $\begin{pmatrix}
    1 & 0\\ 0 & -1
\end{pmatrix}$. From here, the conclusion in (3)(c) follows.

\subsection{Imaginary Quadratic Fixed Field}\label{subsect 3}
Finally, we prove the last part of \Cref{master thm}. First, consider the case where $p = 5$ and $\rho_{E,5}(I_5)\nsubseteq C_\mathrm{ns}(5)$. Then, one can check that $H :=\rho_{E,5}(I_5)\cap C_\mathrm{ns}(5)$ is of order $4$ with $\det H = \{\pm 1\}$. Then, since the determinant acts via the cyclotomic character, we conclude that $\Q_5^{nr}(E[5])^{C_\mathrm{ns}(5)} = \Q_5^{nr}(\sqrt{5})$. Then, since $\rho_{E,5}(D_5)\subseteq C_\mathrm{ns}^+(5)$ contains the index $3$ subgroup of $C_\mathrm{ns}(5)$, we conclude that $H' := \rho_{E,5}(D_5)\cap C_\mathrm{ns}(5)$ has surjective determinant, so in particular, $\Q_5(E[5])^{C_\mathrm{ns}(5)}\cap \Q_5(\mu_5) = \Q_5$. Thus, checking square classes in $\Q_5$, $\Q_5(E[5])^{C_\mathrm{ns}(5)} = \Q_5(\sqrt{10})$. 

Now, we will show that $K:=\Q(E[p])^{C_\mathrm{ns}(p)}$ is quadratic inert at $p$ when we are not in the special case above.

Let $K_\mathfrak{p}$ be the completion of $K$ at a prime $\mathfrak{p}$ lying above $p$, and let $D_\mathfrak{p}\subseteq D_p$ be the subgroup of the decomposition group above $p$ corresponding to $K_\mathfrak{p}$. We know that $[K:\Q] \le 2$ since $[C_\mathrm{ns}^+(p):C_\mathrm{ns}] = 2$. Since $\rho_{E,p}(I_p)\subseteq C_\mathrm{ns}(p)$, we conclude that $K_\mathfrak{p}\subseteq \Q_p^{nr}$. Then, $\rho_{E,p}(I_p)\subseteq \rho_{E,p}(D_\mathfrak{p})\subseteq C_\mathrm{ns}(p)$. In particular, since $[C_\mathrm{ns}(p):\rho_{E,p}(I_p)]$ is of index $1$ or $3$, we get equality on one side or the other. Since no totally ramified Galois extensions of $\Q_p$ of degree $\frac{p^2-1}{3}$ exist, we conclude that $K_\mathfrak{p}\ne \Q_p$. Furthermore, since $K_\mathfrak{p}(E[p])$ is totally tamely ramified, it is Kummer, forcing $\mu_{p+1}\in K_\mathfrak{p}$, so in particular, $K_\mathfrak{p}/\Q_p$ is the unique quadratic unramified extension, making $K$ inert at $p$.

Finally, it remains to show that in any case, $K$ is imaginary:
\begin{lem}\label{ns imaginary}
    Assuming the notation above, $K$ is imaginary.
\end{lem}
The proof of this relies the following proposition:
\begin{prop}[{\cite[Proposition 3.5]{zywina2022possibleindicesgaloisimage}}]\label{imag}
    Given $G\subseteq \GL(2,\Z/n\Z)$, $Y_G(\R)$ is non-empty if and only if there exists some $x\in G$ is conjugate to $\begin{pmatrix}
        1 & 0 \\ 0 & -1
    \end{pmatrix}$ or $\begin{pmatrix}
        1 & 1\\ 0 & -1
    \end{pmatrix}$ in $G$;
\end{prop}
\begin{proof}[Proof of \Cref{ns imaginary}]
    By \Cref{eigenvalue thm}, we get that any $x\in C_{\mathrm{ns}}(p)$ has eigenvalues of the form form $\lambda,\lambda^p$ for some $\lambda\in \F_{p^2}^\times$, while any $y\in C_{\mathrm{ns}}^+(p)\setminus C_{\mathrm{ns}}(p)$ has eigenvalues of the form $\lambda,-\lambda$ for some $\lambda\in \F_{p}^\times$.

    Thus, given $E/\Q$ satisfying the given conditions, under a change of base to $\R$, call it $E_\R$, we conclude that $\im\rho_{E_\R,p}\cong \Gal(\R(E_\R[p])/\R)$ is generated by an element conjugate to $\begin{pmatrix}
        1 & 0\\ 0 & -1
    \end{pmatrix}$ or $\begin{pmatrix}
        1 & 1\\ 0 & -1
    \end{pmatrix}$. Since these matrices both have eigenvalues $\pm 1$, we therefore conclude that the corresponding element of the image of $\rho_{E_\R,p}$ lives in $C_{\mathrm{ns}}^+(p)\setminus C_{\mathrm{ns}}(p)$, so in particular, $\R(E[p])$ is not fixed by $C_{\mathrm{ns}}(p)\cap \im\rho_{E,p}$, forcing the field corresponding to  $C_{\mathrm{ns}}(p)\cap \im\rho_{E,p}$ to be imaginary.
\end{proof}

This finally completes the proof of \Cref{master thm}.

\section{Fiber Products of $X_\mathrm{ns}^+(\ell)$}\label{fib prod}
For primes $p\ge 5$, \cite[Lemma IV.3.4.3]{Serre1968} proves that no proper closed subgroup of $\SL(2,\Z_p)$ which map surjectively onto $\SL(2,\F_p)$ exist. He further proves the analogous result \cite[Exercise 3.4.1]{Serre1968} for $p^n := 2^3,3^2$. From this, he deduces that when $E/\Q$ is non-CM, having $\im\rho_{E,p^n} = \GL(2,\Z/p^n\Z)$ is equivalent to having $\im\rho_{E,p^\infty} = \GL(2,\Z_\ell)$ whenever $p^n\ge 5$. 

In order for the result to break at $p = 3$, it is necessary that the mod-$9$ image is contained in the index $27$ maximal subgroup associated to the the modular curve with LMFDB label \lstinline{9.27.0.a.1}. Later on, Elkies \cite{elkies2006ellipticcurves3adicgalois} provided non-CM elliptic curves defined over $\Q$ with mod-$9$ image contained in this subgroup whose mod-$3$ image is not surjective. We will therefore refer to $X_H$ as the \emph{Elkies curve}. 

The question of precisely when Serre's result breaks at $p^n = 2$ and $4$ was then answered by the Dokchitser brothers \cite{dokchitser}, where they give necessary and sufficient conditions for the mod-$8$ image to be surjective, which we know from Serre, is equivalent to $\rho_{E,2^\infty}$ having full image.

Now, relating this to our question of elliptic curves having $\im\rho_{E,\ell}\subseteq C_\mathrm{ns}^+(\ell)$ for some $\ell$ in a given congruence class, we will investigate how a non-CM elliptic curve falling into the cases outlined by Elkies \cite{elkies2006ellipticcurves3adicgalois} and Dokchitser \cite{dokchitser} affect possible the primes $\ell$ for which $\im\rho_{E,\ell}\subseteq C_\mathrm{ns}^+(\ell)$.

\subsection{The Elkies Curve}
We first consider the case where $E$ has mod-$9$ image conjugate in the unique index $27$ maximal subgroup $H$ of $\GL(2,\Z/9\Z)$, and consider for which primes $\im\rho_{E,\ell}\subseteq C_\mathrm{ns}^+(\ell)$. We begin by proving a purely group-theoretic property of $C_\mathrm{ns}^+(\ell)$ when $\ell\equiv 1\pmod{3}$:

\begin{lem}\label{centrality of t}
    Let $\ell\equiv 1\pmod{3}$. If $t\in C_{\mathrm{ns}}^+(\ell)$ has order $3$ then $t\in Z(C_{\mathrm{ns}}^+(\ell))$.
\end{lem}
\begin{proof}
    It follows from the construction of $C_\mathrm{ns}^+(\ell)$ $$C_{\mathrm{ns}}^+(\ell) \cong \langle x,y | x^{\ell^2-1} = y^2 = 1,\ yxy^{-1} = x^\ell\rangle,$$ where $y$ corresponds to a matrix conjugate to $\begin{pmatrix}
        -1 & 0\\ 0 & 1
    \end{pmatrix}$.
    
    Now, suppose $t = x^ny^m$ has order $3$ in $C_{\mathrm{ns}}^+(\ell)$ for some $n,m\in \N$. Then, $$txt^{-1} = x^ny^mxy^{-m}x^{-n} = \begin{cases}
        x & m\equiv 0\pmod{2},\\
        x^\ell & m\equiv 1\pmod{2},
    \end{cases}$$ so in particular, conjugation by $t$ yields an automorphism $\varphi_t\in \Aut(\langle x\rangle)$ whose order is determined by the parity of $m$. Since the order of $\varphi_t$ must be a divisor of the order of $t$, we conclude that $\varphi_t$ must be trivial, so in particular, $m\equiv 0\pmod{2}$. Thus $t = x^n$, so $t$ commutes with $x$, and furthermore, $$yty^{-1} = yx^ny^{-1} = (x^n)^\ell = t^\ell = t,$$ since $\ell$ is congruent to $1$ modulo the order of $t$ in $C_{\mathrm{ns}}^+(\ell)$. Thus $t\in Z(C_{\mathrm{ns}}^+(\ell))$, as desired.
\end{proof}

Now, in order to use this result, we recall the result of Serre \cite[Section 5.6]{serre1972}, where he proved that if an elliptic curve $E/\Q_3$ has potential good reduction has $e_3 = 12$, then $\Phi_3$ is a non-abelian semi-direct product $C_3\rtimes C_4$. Furthermore, since $e_3\cdot \nu_3(\Delta_{E})\equiv 0\pmod{12}$, it is sufficient that $\gcd(12,\nu_3(\Delta_{E})) = 1$ to get this, which allows us to prove the following:
\begin{thm}
    Suppose $E/\Q_3$ has integral $j$-invariant and $\nu_3(\Delta_{E})$ is prime to $12$. Then, for any prime $\ell\equiv 1\pmod{3}$, $\im\rho_{E,\ell}\nsubseteq C_{\mathrm{ns}}^+(\ell)$.
\end{thm}
\begin{proof}
    Since $\gcd(\nu_3(\Delta_{E}),12) = 1$, we conclude that $\Phi_3\cong C_3\rtimes C_4$ is not abelian. Now, consider $\im\rho_{E,\ell}$ for some prime $\ell\equiv 1\pmod{3}$. By the Néron-Ogg Shafarevich criterion, $\Gal(\Q_3(E[\ell])^{nr} / \Q_3^{nr})\cong \Phi_3$, meaning that $$C_3\rtimes C_4\cong \Phi_3\cong \Gal(\Q_3(E[\ell])^{nr}/\Q_3^{nr})\hookrightarrow\im\rho_{E,\ell}.$$ However, by our previous result, all elements of order $3$ are central in $C_{\mathrm{ns}}^+(\ell)$, so $C_3\rtimes C_4$ cannot embed into any subgroup of $C_{\mathrm{ns}}^+(\ell)$ as a non-abelian semi-direct product of $C_3$. Thus, $\im\rho_{E,\ell}\nsubseteq C_{\mathrm{ns}}^+(\ell)$, as desired.
\end{proof}

Thus, in order to show that any $E/\Q_3$ with $\im\rho_{E,9}\subseteq H$ cannot have $\im\rho_{E,\ell}\subseteq C_\mathrm{ns}^+(\ell)$ for any $\ell\equiv 1\pmod{3}$, it suffices to prove that having the mod-$9$ image contained in $H$ forces $\nu_3(\Delta_{E})$ to be prime-to-$12$:
\begin{lem}
    Let $H\subseteq \GL(2,\Z/9\Z)$ be the maximal subgroup of order $144$. Then, for any $\ell\equiv 1\pmod{3}$, the modular curve $X_H\times X_{\mathrm{ns}}^+(\ell)$ has no $\Q_3$-points.
    \end{lem}
\begin{proof}
As is shown by Sutherland \cite{Sutherland_2017}, the $j$-map from $X_H$ has the following form: $$j(t) :=\frac{3^7(t^2-1)^3(t^6+3t^5+6t^4+t^3-3t^2+12t+16)^3(2t^3+3t^2-3t-5)}{(t
^3-3t-1)^9}.$$ Suppose $E/\Q_3$ has $j_{E} = j(t)$ for some $t\in \Q_3$. Homogenizing this rational function with $t = \frac{a}{b}\in \Q_3$ for some $a,b\in\Z_3$ relatively prime, we get that $$j_{E} = \frac{3^7(a^2-b^2)^3(a^6+3a^5b+6a^4b^2+a^3b^3-3a^2b^4+12ab^5+16b^6)^3(2a^3+3a^2b-3ab^2-5b^3)}{(a^3-3ab^2-b^3)^9}.$$ Since $\gcd(a,b) = 1$, they can not both have non-zero $3$-adic valuation. Thus, either $\nu_3(a) = \nu_3(b) =0$, or precisely one of them has positive valuation while the other remains a unit. However, one can quickly check that if either $a$ or $b$ has non-zero $3$-adic valuation, then $\nu_3(j_{E})=  7$. In this case, writing $$j_{E} = \frac{6912A^3}{4A^3+27B^2}$$ for some $A,B\in\Z_3$, we see that $$7 = \nu_3(j_{E}) = 3+3\nu_3(A) - \nu_3(4A^3+27B^2) \le 3+3\nu_3(A) - \min\{3\nu_3(A), 3+2\nu_3(B)\},$$ so in particular $$\nu_3(\Delta_{E}) = \min\{3\nu_3(A), 3+2\nu_3(B)\} = 3+2\nu_3(B)<3\nu_3(A),$$ and hence, $$7 = 3+3\nu_3(A) - \nu_3(\Delta_{E}).$$ Rewriting this system of equations, we see $$\nu_3(\Delta_{E}) = 3\nu_3(A) - 4 = 3+2\nu_3(B),$$ so in particular, neither $2$ nor $3$ divide $\nu_3(\Delta_{E})$. Thus, $\gcd(\nu_3(\Delta_{E}),12) = 1$.

Thus it only remains to check the cases where $a$ and $b$ are both units in $\Z_3$. If $a\equiv b\pmod{3}$, then $2a^3+2a^2b-3ab^2 - 5b^3\equiv 0\pmod{3}$ and a direct computation will show that $2a^3+2a^2b-3ab^2 - 5b^3\not\equiv 0\pmod{9}$, forcing $\nu_3(2a^3+2a^2b-3ab^2 - 5b^3) = 1$. Similarly, one can show that $\nu_3(3a^2-3ab^2-b^3) = 1$. Then, since $\nu_3(a^2-b^2)\ge 2$, and the middle expression in the numerator, has $3$-adic valuation at least $1$, by a process similar as in the previous case, one can conclude that neither $2$ nor $3$ can divide $\nu_3(\Delta_E)$.

Finally, if $a\not\equiv b\pmod{3}$, then $\frac{a}{b}\equiv 2\pmod{3}$, so $\nu_3(j_E) = 7+3\nu_3(a^2-b^2)\ge 10$, from which a similar argument gives us that $2$ and $3$ cannot divide $\nu_3(\Delta_E)$.

Thus in any case, if $j_E$ is parametrized by $X_H$, then $\nu_3(\Delta_{E})$ is prime to $12$, and furthermore, $j_{E}\in \Z_3$. Combining this with our previous theorem, we conclude that any elliptic curve $E/\Q_3$ with $j_{E}$ parameterized by $X_H$ cannot have $\im\rho_{E,\ell}\subseteq C_{\mathrm{ns}}^+(\ell)$ for any prime $\ell\equiv 1\pmod{3}$, completing the proof.
\end{proof}

Now, we can combine this with the following result of Lemos to get our first big result:
\begin{prop}[\cite{lemos2017serresuniformityconjectureelliptic}]
    Let $E/\Q$ be a non-CM elliptic curve with $\im\rho_{E,\ell}\subseteq C_\mathrm{ns}^+(\ell)$ for some $\ell>3$. Then, $E$ does not admit any non-trivial cyclic rational isogenies.
\end{prop}
\begin{thm}\label{thrm mod 3}
    Let $E/\Q$ be non-CM with $\im\rho_{E,\ell}\subseteq C_\mathrm{ns}^+(\ell)$ for some $\ell\equiv 1\pmod{3}$. Then, either $\im\rho_{E,3^\infty} = \GL(2,\Z_3)$ or $\im\rho_{E,3}\subseteq C_\mathrm{ns}^+(3)$. 
\end{thm}
\begin{proof}
    By the previous lemma, any non-CM elliptic curve $E/\Q$ with $\im\rho_{E,\ell}\subseteq C_\mathrm{ns}^+(\ell)$ for some $\ell\equiv 1\pmod{3}$ must necessarily either have full $3$-adic image or must have mod-$3$ image properly contained in $\GL(2,\F_3)$. 
    
    Then, recall that the only two maximal subgroups of $\GL(2,\F_3)$ with full determinant are $C_\mathrm{ns}^+(3)$ and the Borel subgroup. In particular, by the preceeding proposition, $E$ cannot have a rational cyclic $3$-isogeny, so $\im\rho_{E,3}$ cannot be contained in a Borel subgroup. This leaves us in the case where $\im\rho_{E,3}\subseteq C_\mathrm{ns}^+(3)$, as desired.
\end{proof}
\begin{rem}
    Through the classifications of $3$-adic images found in \cite[Theorem 1.9]{furio2026effectiveboundsadelicgalois} and \cite[Theorem 3.5]{rakvi2025possibilities3adicgaloisimages}, we can also conclude that the latter case corresponds to $\langle\im\rho_{E,3^\infty},-I\rangle$ being the full inverse image of $C_\mathrm{ns}^+(3)$, $C_\mathrm{sp}^+(3)$, $C_\mathrm{ns}^+(9)$, or being the subgroup associated to the modular curve LMFDB label \lstinline{9.9.0.a.1}, \lstinline{9.18.0.a.1}, or \lstinline{9.18.0.d.1}.
\end{rem}

We will return to this result at a much later date, but for now we move to questions about the $2$-adic image.

\subsection{Square Discriminant}
We now begin our long journey working with how having $\im\rho_{E,\ell}\subseteq C_\mathrm{ns}^+(\ell)$ affects the $2$-adic image. The result alluded to before which makes this question plausible is the following:

\begin{prop}[{\cite[Page 962]{dokchitser}}]
    Given an elliptic curve $E: y^2 = x^3+ax+b$ defined over $\Q$, we have the following:\begin{enumerate}
        \item $\im\rho_{E,2}$ is surjective if and only if $f(x) = x^3+ax+b$ is irreducible and $\Delta_E\notin(\Q^\times)^2$;
        \item $\im\rho_{E,4}$ is surjective if and only if $\im\rho_{E,2}$ is surjective, $\Delta_E\notin -1\cdot(\Q^\times)^2$, and $j_E\ne -4t^3(t+8)$ for any $t\in\Q$;
        \item $\im\rho_{E,8}$ is surjective if and only if $\im\rho_{E,4}$ is surjective and $\Delta_E\notin \pm2\cdot (\Q^\times)^2$.
    \end{enumerate}
    Furthermore, $j_E = -4t^3(t+8)$ if and only if $\im\rho_{E,4}\subseteq C_\mathrm{ns}^+(4)$.
\end{prop}

Before considering how this impacts the possible primes $\ell$ for which $\im\rho_{E,\ell}\subseteq C_\mathrm{ns}^+(\ell)$, we consider how the cases outlined by the Dokchitser brothers mesh's with the previous case outlined by Elkies. To do so, we supply the following standard result from the literature:
\begin{prop}[{\cite[Part (c) of proof of Proposition VII.5.5]{AEC}}]
    Given $E/\Q_p$ with potential good reduction at $p\ge 3$, then given any $K_\mathfrak{p}/\Q_p$, if there exists a model for $E_\mathfrak{p}$ in Legendre form $y^2 = (x-\lambda_1)(x-\lambda_2)(x-\lambda_3)$, then $E_\mathfrak{p}$ admits a form over $K_\mathfrak{p}$ with good reduction.
\end{prop}
\begin{cor}\label{quad ext}
    If $E/\Q_p$ has potential good reduction, then it achieves it over a quadratic extension of $\Q_p(E[2])$.
\end{cor}
\begin{proof}
    Follows from part (a) of the proof of \cite[Proposition III.1.7]{AEC} along with previous proposition.
\end{proof}

We will return to use this result again later in this section, but for now, we get the following:

\begin{thm}\label{mixing Elkies and Dok}
    Let $H\subseteq \GL(2,\Z/9\Z)$ be the index $27$ maximal subgroup, and let $E/\Q$ be a non-CM elliptic curve with $\im\rho_{E,9}\subseteq H$. Then $\im\rho_{E,2^\infty} = \GL(2,\Z_2)$.
\end{thm}
\begin{proof}
    First, we will show that $\rho_{E,2}(I_3) = \GL(2,\F_2)$ by showing that $\Q_3(E_3[2])/\Q_3$ is a totally ramified $\mathfrak{S}_3$-extension. Since any such $E_3/\Q_3$ has $\gcd(\nu_3(\Delta_{E_3}),12) = 1$, we conclude that $\Q_3^{nr}(T_2(E_3))$ is a degree $12$ extension of $\Q_3^{nr}$. Then, by \Cref{quad ext}, we conclude that $\Q_3^{nr}(T_2(E_3)) /\Q_3^{nr}(E_3[2])$ has degree at most $2$. Since $\Q_3^{nr}(E_3[2])$ is at worst an $\mathfrak{S}_3$-extension of $\Q_3^{nr}$, this proves that $\Q_3(E_3[2])/\Q_3$ is a totally ramified $\mathfrak{S}_3$-extension.
    
    From this, we conclude that $3$ divides the squarefree part of $\Delta_E$, so in particular, $\Delta_E$ is not in the square classes of $\Q^\times/(\Q^\times)^2$ corresponding to $-1,\pm2$. Hence, by the result of \cite{dokchitser}, $\im\rho_{E,2^\infty} = \GL(2,\Z_2)$ if and only if $\im\rho_{E,4}\nsubseteq C_\mathrm{ns}^+(4)$. However, since $C_3\rtimes C_4\cong \Phi_3\hookrightarrow \im\rho_{E,4}$, one can conclude that through a short computation that $\im\rho_{E,4}\nsubseteq C_\mathrm{ns}^+(4)$, forcing $\im\rho_{E,2^\infty} = \GL(2,\Z_2)$, as desired.
\end{proof}
\begin{cor}
    The modular curves with the following LMFDB labels have no non-CM rational points:\begin{enumerate}
        \item \lstinline{18.54.2.a.1};
        \item \lstinline{18.81.4.a.1};
        \item \lstinline{36.54.2.a.1};
        \item \lstinline{36.108.6.g.1};
        \item \lstinline{72.54.2.a.1};
        \item \lstinline{72.54.2.b.1}.
    \end{enumerate}
\end{cor}

Now, returning to our quest at hand, consider the case where $\im\rho_{E,2}$ is not surjective. We begin by supplying the following which is a standard result from the literature:

\begin{lem}\label{equivalence of sq disc}
    Given $E/k$ with $\mathrm{char}(k)\ne 2$, the image of the mod-$2$ Galois representation is contained in $C_3$ if and only if $\Delta_E\in (k^\times)^2$. 
\end{lem}
\begin{proof}
    See \cite[Theorem 2.8]{ConradCubicQuartic}.
\end{proof}

Now, recalling our results from \Cref{supersingular} and \Cref{quad ext}, we are able to prove the following:
\begin{lem}
    Suppose $E/\Q_p$ has $\im\rho_{E,p}\subseteq C_{\mathrm{ns}}^+(p)$ with $\Delta_{E}\in (\Q_p^\times)^2$ for some prime $p\ge 5$ not equal to $7$. Then, $\Q_p(E[2])/\Q_p$ is unramified.
\end{lem}
\begin{proof}
    Since $\Delta_{E}$ is square in $\Q_p$, we conclude that $\im\rho_{E,2}\hookrightarrow C_3$. If $\im\rho_{E,2} = \{1\}$, there is nothing to prove, so it suffices to check the case where $\im\rho_{E,2}\cong C_3$. 

    Then, $\Q_p(E[2])$ is cyclic Galois of degree $3$ over $\Q_p$, and $E$ achieves good supersingular reduction over a quadratic extension of $\Q_p(E[2])$ by \Cref{supersingular} and \Cref{quad ext}.
    
    Assume towards contradiction $\Q_p(E[2])$ is tamely ramified. Then the $2$-division field is a cubic Kummer extension (see \Cref{kummer}), so $\zeta_3 \in \Q_p$, which in particular forces $p\equiv 1\pmod{3}$. Now, recall that the $j$-invariant $0\in\F_p$ is ordinary for any $p\equiv 1\pmod{3}$, so in particular $j_E\not\equiv 0\pmod{p}$. Thus, checking Kodaira types, we conclude that $3\mid \gcd(12,\nu_p(\Delta_{E}))$. However, this therefore implies that $E$ achieves good reduction over an extension with ramification index a divisor of $4$, and hence, $e(\Q_p(E[4])/\Q_p)$ divides $4$, contradicting $e(\Q_p(E[2])/\Q_p) = 3$.
\end{proof}
\begin{cor}
    With the hypotheses above, there exists some $d\in \Q_p$ so that $E^{(d)}/\Q_p$ has good supersingular reduction.
\end{cor}
\begin{proof}
    Since $\Q_p(E[2])/\Q_p$ is unramified and $E$ achieves good reduction over a quadratic extension $K_\mathfrak{p}$ of $\Q_p(E[2])$, we conclude that either $e(K_\mathfrak{p}/\Q_p(E[2])) = 2$, in which case the minimal discriminant of $E$ has $p$-adic valuation $6$, or $K_\mathfrak{p}/\Q_p$ is unramified, in which case $E$ has good reduction. In either case, since $p\ge 5$, by \Cref{twisting lemma}, we conclude that there exists a quadratic twist $E^{(d)}/\Q_p$ with good supersingular reduction.
\end{proof}

Before continuing, we supply the following standard result which we will come back to over and over:
\begin{lem}
    Given an elliptic curve $E/k$ for $k$ any characteristic $0$ field, if $\im\rho_{E,n}\subseteq H$ for some subgroup $H\subseteq \GL(2,\Z/n\Z)$ with $-I\in H$, then for any $d\in k^\times$, $\im\rho_{E^{(d)},n}\subseteq H$.
\end{lem}
\begin{proof}
    Given $\sigma\in \Gal_k$, $\rho_{E^{(d)},n}(\sigma) = \chi_d(\sigma)\cdot \rho_{E,n}(\sigma)$, where $$\chi_d: \Gal_k\to \{\pm 1\},\qquad \sigma\mapsto \frac{\sigma(\sqrt{d})}{\sqrt{d}}.$$
\end{proof}

\begin{thm}
    Given any prime $\ell\equiv 1\pmod{4}$, the modular curve $X_{\mathrm{ns}}^+(\ell)\times X_{\mathrm{ns}}(2)$ has $\Q_\ell$-points.
\end{thm}
\begin{proof}
    Assume towards contradiction there exists such an elliptic curve $E/\Q_\ell$. By our previous result, since $E$ either has good reduction or achieves it over a quadratic twist $E^{(d)}$ and $-I\in C_{\mathrm{ns}}^+(\ell)$, we get that $\im\rho_{E,\ell}\subseteq C_\mathrm{ns}^+(\ell)$ if and only if $\im\rho_{E^{(d)},\ell}\subseteq C_\mathrm{ns}^+(\ell)$. Thus, without loss of generality, we can assume $E$ has good supersingular reduction.

    Then, since $\ell\equiv 1\pmod{4}$, we conclude that $|\widetilde{E}(\F_\ell)| = p+1$, which is congruent to $2$ modulo $4$. In particular, $|\widetilde{E}(\F_\ell)[2]| = 2$. 
    
    From this we can conclude that $\Gal(\F_\ell(\widetilde{E}[2])/\F_\ell) \cong C_2$. However, we showed in \Cref{equivalence of sq disc} that such an elliptic curve cannot have square discriminant in $\F_\ell$, and hence, $E/\Q_\ell$ cannot have square discriminant in $\Q_\ell$, giving us a contradiction.
\end{proof}
In particular, if we have $E/\Q$ non-CM with $\im\rho_{E,\ell}\subseteq C_\mathrm{ns}^+(\ell)$ for some $\ell\equiv 1\pmod{4}$, then $C_3\hookrightarrow \im\rho_{E,2}$ by \cite{lemos2017serresuniformityconjectureelliptic}, and $C_2\hookrightarrow \im\rho_{E,2}$ since $\Delta_E\notin (\Q^\times)^2$. Thus, $\im\rho_{E,2} = \GL(2,\F_2)$. 

Now, in order to apply the result from Dokchitser \cite{dokchitser} and impose restrictions on the mod-$4$ image, we supply the following:

\begin{lem}\label{square det}
    Given $E/\Q_\ell$ with $\im\rho_{E,\ell}\subseteq C_{\mathrm{ns}}^+(\ell)$ for some $\ell\equiv 1\pmod{4}$, we get that $\Delta_{E}\in u\cdot (\Q_\ell^\times)^2$ for some quadratic non-residue $u\in\Z_\ell^\times$. In particular, $\Q_\ell(\sqrt{\Delta_{E}})$ is quadratic unramified.
\end{lem}
\begin{proof}
    Since $j_{E}\not\equiv 1728\pmod{\ell}$, we get that the $\ell$-adic valuation of $\Delta_{E}$ is even, and $\Delta_{E}\notin (\Q_\ell^\times)^2$ leaves us with only one square class left.


\end{proof}
From this, point applying the result from Dokchitser \cite{dokchitser} makes the mod-$4$ question easy:
\begin{lem}\label{ell 1 mod 4}
    Given $E/\Q$, if there exists $\ell\equiv 1\pmod{4}$ with $\im\rho_{E,\ell}\subseteq C_{\mathrm{ns}}^+(\ell)$, then either $\im\rho_{E,4} = \GL(2,\Z/4\Z)$ or $\im\rho_{E,4}\subseteq C_\mathrm{ns}^+(4)$.
\end{lem}
\begin{proof}
    Since $\ell\equiv 1\pmod{4}$, $-1$ is a quadratic residue modulo $\ell$, but $\Delta_E\notin (\Q_\ell^\times)^2$ then yields $\Delta_E\notin -1\cdot (\Q^\times)^2$.
\end{proof}

Finally, to extend our view to the $2$-adic image, we know that for non-CM elliptic curves $E/\Q$, $\im\rho_{E,2^\infty} = \GL(2,\Z_2)$ if and only if $\Delta_E\notin \pm2\cdot (\Q^\times)^2$ and $\im\rho_{E,4} = \GL(2,\Z/4\Z)$. When $\im\rho_{E,\ell}\subseteq C_\mathrm{ns}^+(\ell)$ for some $\ell\equiv 1\pmod{4}$, we get $\Delta_E$ has squarefree part which is a quadratic non-residue modulo $\ell$, so in order to ensure $\Delta_E\notin \pm 2\cdot (\Q^\times)^2$, it suffices for $\pm 2$ to be a quadratic residue modulo $\ell$. Since $-1$ is a quadratic residue already, this reduces to $2$ being a quadratic residue, which occurs precisely when $\ell\equiv 1\pmod{8}$. Thus we get the following:
\begin{cor}\label{p 1 mod 4 classification}
    Let $E/\Q$ be a non-CM elliptic curve with $\im\rho_{E,\ell}\subseteq C_\mathrm{ns}^+(\ell)$ for some $\ell\equiv 1\pmod{8}$. Then, either $\im\rho_{E,4}\subseteq C_\mathrm{ns}^+(4)$ or $\im\rho_{E,2^\infty} = \GL(2,\Z_2)$.
\end{cor}

We will elaborate further on the case where $\im\rho_{E,4}\subseteq C_\mathrm{ns}^+(4)$ in the coming sections.

\section{Double Covers of Modular Curves}\label{deg 2}
Now, using our results concerning fiber products of modular curves of prime power level, we turn to the natural next step, which is when the modular curve $X_H$ is a degree $2$ cover for some fiber product of modular curves of prime power level, but itself is not decomposable as such. The existence of rational points on such a modular curve corresponds to an \emph{order two entanglement}, which formally is the following:
\begin{defn}\label{entan}
    Given an elliptic curve $E/k$ for some field $k$, and any relatively prime $r,s$, we say that $E$ has an \emph{$(r,s)$-entanglement of order $n$} if $k(E[r])\cap k(E[s])$ is a degree $n$ extension of $k$.
\end{defn}
When such an entanglement occurs and $\mathrm{char}(k) = 0$, if $H^r :=\im\rho_{E,r}$ $H^s := \im\rho_{E,s}$, and $H := \im\rho_{E,rs}$, then taking inverse images of $H^s$ and $H^r$ inside $\GL(2,\Z/rs\Z)$, we get that $H\subset H^s\cap H^r$ is of index $n$. When $n = 2$, we will see that this question is simplified greatly by the existence of a group law on all index $\le 2$ subgroups of $H^s\cap H^r$.

\subsection{Group Law on Index 2 Subgroups} Given a group $G$, let $$\mathscr{H}_G := \{H\subseteq G : [G:H] = 2\}.$$ This admits a binary operation $$\star: \mathscr{H}_G\times \mathscr{H}_G\to \mathscr{H}_G,\qquad H_1\times H_2 \mapsto (H_1\cap H_2)\cup (H_1\cup H_2)^c\subseteq G$$ induced by the group law on $\Hom(G,\F_2)$. For more in-depth discussion, see \cite[Section 3]{Liang_2019}. This gives us an intuitive way to identify intermediate quadratic extensions in towers of field extensions:

\begin{lem}
    Suppose $F/K$ is a Galois extension with $G := \Gal(F/K)$. If $H_1,H_2\in \mathscr{H}_G$ correspond to $K(\sqrt{d_1}),K(\sqrt{d_2})$, respectively, then $H_1\star H_2$ corresponds to $K(\sqrt{d_1d_2})$.
\end{lem}
\begin{proof}
    Consider $\sqrt{d_1d_2}\in F$. Notice that any $\sigma\in H_1\cap H_2$ fixes $\sqrt{d_1d_2}$. Furthermore, if $\sigma\notin H_1\cup H_2$, then $\sigma$ does not fix $\sqrt{d_1}$ nor does it fix $\sqrt{d_2}$, but this yields $\sigma(\sqrt{d_1d_2}) = \sigma(\sqrt{d_1})\sigma(\sqrt{d_2}) = (-\sqrt{d_1})(-\sqrt{d_2}) = \sqrt{d_1d_2}$. Thus, $H_1\star H_2$ fixes $\sqrt{d_1d_2}$, and since $H_1\star H_2\subseteq G$ is normal and is index $2$ unless $H_1 = H_2$, we conclude that $H_1\star H_2 = \Gal(F/K(\sqrt{d_1d_2}))$.
\end{proof}

Since we will be using this construction primarily in the case where $G$ is a direct product, we supply the following theorem to make our lives a whole lot easier:

\begin{lem}
    Given a direct product $G\cong G_1\times G_2\times\dots\times G_n$, we get the following:\begin{enumerate}
        \item $\mathscr{H}_G$ is an $\F_2$-vectorspace with order $2^{\dim_{\F_2} \mathscr{H}_G} = |\Hom(G^{\mathrm{ab}},\F_2)| = \prod_{i=1}^n |\Hom(G_i^{\mathrm{ab}},\F_2)| = 2^{\sum_{i=1}^n \dim_{\F_2} \mathscr{H}_{G_i}}$;
        \item The inclusion map $\iota: G_i\hookrightarrow G$ induces a map $\iota^*: \mathscr{H}_{G_i}\hookrightarrow \mathscr{H}_G$ defined $H\mapsto \pi^{-1}(H)$, where $\pi: G\to G_i$ is the canonical projection map;
        \item For $i = 1,2,\dots,n$, let $\mathscr{B}_i$ be an $\F_2$-basis for $\mathscr{H}_{G_i}$. Then, $\mathscr{B} := \bigcup_{i=1}^n \iota_i^*(\mathscr{B}_i)$ forms an $\F_2$-basis for $\mathscr{H}_G$.
    \end{enumerate}
\end{lem}
\begin{proof}
    (1) Given a group $G$, we have a bijection between $\mathscr{H}_G$ and $\Hom(G,\F_2)$, and since non-trivial homomorphisms from a group $G$ onto abelian groups (like $\F_2$) factor through $G^{\mathrm{ab}}$, we conclude $$|\mathscr{H}_G| = |\Hom(G,\F_2)| = |\Hom(G^{\mathrm{ab}},\F_2)|.$$ The remainder of the theorem statement part (1) is a standard result for $\F_2$-vectorspaces.

    (2) Given $H,H'\in \mathscr{H}_{G_i}$ for some $i = 1,2,\dots,n$, we get that\begin{align*}
        \pi^{-1}(H\star H') &= \pi^{-1}\left((H\cap H')\cup (H\cup H')^c\right)\\
        &= \left(\pi^{-1}(H)\cap \pi^{-1}(H') \right) \cup \left(\pi^{-1}(H) \cup \pi^{-1}(H')\right)^c\\
        &= \pi^{-1}(H)\star \pi^{-1}(H'),
    \end{align*} as desired. Injectivity and well-definedness follow from its construction.

    (3) Since $\mathscr{H}_{G_i}$ embeds into $\mathscr{H}_G$ for all $i = 1,2,\dots,n$, with $\iota^*(\mathscr{H}_{G_i}) \cap \iota^*(\mathscr{H}_{G_j}) = \{G\}$ for all $i\ne j$, and $\dim_{\F_2} \mathscr{H}_G = \sum_{i=1}^n \dim_{\F_2} \mathscr{H}_{G_i}$, we conclude that $\mathscr{H}_G \cong \prod_{i=1}^n \mathscr{H}_{G_i}$. 
\end{proof}

The second part of this result allows us to reduce the problem of finding a basis for $\mathscr{H}_G$ to finding one for $\mathscr{H}_{G_i}$ for $i = 1,2,\dots,n$, and taking preimages under $\pi: G\to G_i$. Motivated by this, we supply the following:
\begin{lem}\label{bases}
    Assuming the notation above, we have the following:\begin{enumerate}
        \item if $G := \GL(2,\Z/\ell^n\Z)$, then $$|\Hom(G^{\mathrm{ab}},\F_2)| = \begin{cases}
        4 & \ell = 2\text{ and }n>1,\\
        2 & \text{otherwise}.
    \end{cases},$$ so $$\dim_{\F_2}\mathscr{H}_G= \begin{cases}
        2 & \ell = 2\text{ and }n>1,\\
        1 & \text{otherwise}.
    \end{cases}$$
        \item if $G := C_{\mathrm{ns}}^+(\ell)\subset \GL(2,\F_\ell)$ for some prime $p>2$, then $|\Hom(G^{\mathrm{ab}}, \F_2)| = 4$, so $\dim_{\F_2}\mathscr{H}_G = 2$.
    \end{enumerate}
\end{lem}
\begin{proof}
    (1) First, suppose $\ell^n = 2$. Then, by its identification with $\mathfrak{S}_3$, we get that $[G;G]\cong C_3$. Now, suppose $\ell^n>2$. Then, given $xyx^{-1}y^{-1}\in [G;G]$, we get $\det (xyx^{-1}y^{-1}) = 1$, so $[G;G]\subseteq \SL(2,\Z/p^n\Z)$. Furthermore, since $\det: G\to (\Z/\ell^n\Z)^\times$ defines a non-trivial group homomorphism onto an abelian group, we get that $[G;G]\subseteq \ker \det = \SL(2,\Z/\ell^n\Z)$, giving us the reverse containment. Thus, $$[G;G] \cong \begin{cases}
        C_3 & \ell^n = 2,\\
        \SL(2,\Z/\ell^n\Z) & p^n>2,
    \end{cases}$$ which then forces $$G^{\mathrm{ab}}\simeq \begin{cases}
        \F_2 & \ell = 2,\\
        (\Z/\ell^n\Z)^\times & \ell>2,
    \end{cases}$$ giving us $$|\Hom(G^{\mathrm{ab}},\F_2)| = \begin{cases}
        4 & \ell = 2\text{ and }n>1,\\
        2 & \text{else}.
    \end{cases}$$

    (2) It follows from the presentation for $C_{\mathrm{ns}}^+(\ell)$ (see \Cref{centrality of t}) that its abelianization is isomorphic to $\F_\ell^\times \times \F_2$ for odd primes $\ell$, giving us our desired result.
\end{proof}

\begin{lem}
    Suppose $H_1,H_2,H_3\in \mathscr{H}_G$ are distinct proper subgroups of $G$ which share an index $2$ subgroup $H':= H_1\cap H_2\cap H_3$. Then $G = H_1 \star H_2\star H_3$.
\end{lem}
\begin{proof}
    For $i = 1,2,3$, let $\psi_i\in \Hom(G,\F_2)$ be the map corresponding to $H_i$, and define $\Phi:= (\psi_1,\psi_2): G\to \F_2^2$. One can notice that if $\Phi$ were not to be surjective, then we would have linear dependence among $\psi_1$ and $\psi_2$ over $\F_2$, which is impossible as $\psi_1\ne \psi_2$. Then, $\ker\Phi = H'$ gives us an isomorphism $G/H'\xrightarrow{\sim} \F_2^2$.
    
    Now, since $H'\subseteq \ker \psi_i$ is of index $2$ and hence normal for $i = 1,2,3$, passage to the quotient yields $\widehat{\psi}_i: G/H'\to \F_2$. Since $G/H'\cong \F_2^2$, we can identify $\widehat{\psi}_i\in \Hom(\F_2^2,\F_2)$ as being distinct maps for $i = 1,2,3$. However, since $\Hom(\F_2^2,\F_2)$ is a $2$ dimensional $\F_2$-vectorspace, we therefore conclude that $\widehat{\psi}_1,\widehat{\psi}_2$, and $\widehat{\psi}_3$ are linearly dependent over $\F_2$. It is not hard to believe that $X:=\{\psi\in \Hom(G,\F_2) : H'\subset \ker\psi\}$ is in fact a subspace of $\Hom(G,\F_2)$, which then embeds into $\Hom(\F_2^2,\F_2)$ through passage to the quotient. Thus, since $\widehat{\psi}_1+\widehat{\psi}_2+\widehat{\psi}_3 = 0\in \Hom(\F_2^2,\F_2)$ with $X\hookrightarrow \Hom(\F_2^2,\F_2)$, we get that $\psi_1+\psi_2+\psi_3 = 0\in X\subset \Hom(G,\F_2)$, completing the proof.
\end{proof}

Now, given two relatively prime $r,s$, consider $C_\mathrm{ns}^+(rs)$. Let $G$ be the intersection of the inverse images of $C_\mathrm{ns}^+(r)$ and $C_\mathrm{ns}^+(s)$ inside $\GL(2,\Z/rs\Z)$. Then, since $\gcd(r,s) = 1$, it is not difficult to conclude that $[G:C_\mathrm{ns}^+(rs)] = 2$. Then, if we let $H_\mathrm{ns}^r$ and $H_\mathrm{ns}^s$ be the inverse images of $C_\mathrm{ns}(r)$ and $C_\mathrm{ns}(s)$, respectively, inside $G$, we see that $C_\mathrm{ns}^+(rs)$, $H_\mathrm{ns}^r$, and $H_\mathrm{ns}^s$ all contain $C_\mathrm{ns}(rs)$ as an index $2$ subgroup.

Thus we have the following subgroup lattice of strictly index $2$ containments:
\[\begin{tikzcd}
	&& G && \\
	\\
	{H_\mathrm{ns}^r} && {C_\mathrm{ns}^+(rs)} && {H_\mathrm{ns}^s} \\
	\\
	&& {C_\mathrm{ns}(rs)}
	\arrow[no head, from=1-3, to=3-1]
	\arrow[no head, from=1-3, to=3-3]
	\arrow[no head, from=1-3, to=3-5]
	\arrow[no head, from=3-1, to=5-3]
	\arrow[no head, from=3-3, to=5-3]
	\arrow[no head, from=3-5, to=5-3]
\end{tikzcd}\]
From this, we conclude the following:
\begin{cor}
    Given relatively prime integers $r,s$, let $G$ be the intersection of the inverse images of $C_\mathrm{ns}^+(r)$ and $C_\mathrm{ns}^+(s)$ inside $\GL(2,\Z/rs\Z)$. Then, assuming the notation above, $$C_\mathrm{ns}^+(rs) = H_\mathrm{ns}^r\star H_\mathrm{ns}^s.$$
\end{cor}

\subsection{Applying the Group Law on $X_\mathrm{ns}^+(p)$} We will ultimately be applying this group law in the two relevant cases from \Cref{ell 1 mod 4} and \Cref{p 1 mod 4 classification}. Specifically, we will apply it to the full inverse image of $C_\mathrm{ns}^+(\ell)$ inside $\GL(2,\Z/8\ell\Z)$, and then to the subgroup of $\GL(2,\Z/8\ell\Z)$ corresponding to $C_\mathrm{ns}^+(\ell)\times C_\mathrm{ns}^+(4\ell)$.

First, we supply the following translation of \Cref{master thm} into the language of our group law:\begin{lem}\label{master thm translation}
    Given $E/\Q$ with $\im\rho_{E,\ell}\subseteq C_\mathrm{ns}^+(\ell)$, let $d_\mathrm{ns}$ be a squarefree integer with $\Q(\sqrt{d_\mathrm{ns}}) =\Q(E[\ell])^{C_\mathrm{ns}(\ell)}$. Then, for $\ell>7$, $d_\mathrm{ns} \in u\cdot (\Q_\ell^\times)^2$ for some quadratic non-residue $u\in \Z_\ell^\times$, and when $\ell = 5$, $d_\mathrm{ns}\in 2\cdot(\Q_5^\times)^2$ or $d_\mathrm{ns}\in 10\cdot(\Q_5^\times)^2$. In general, $d_\mathrm{ns}<0$.
\end{lem}
\begin{proof}
    See \Cref{master thm}.
\end{proof}
\begin{notn}\label{notation}
    Given a subgroup $G$ of $\GL(2,\Z/8\ell\Z)$ for some odd prime $\ell$ and an elliptic curve $E/\Q$, we will adopt the following notation:
    \begin{enumerate}
        \item $H_\Delta := \{x\in G : \langle x\pmod{2}\rangle\hookrightarrow C_3\}$, with $d_\Delta := \bar{\Delta}_E$ (the squarefree part of $\Delta_E$);
        \item $H_\mathrm{ns} := \{x\in G : \langle x\pmod{\ell}\rangle \hookrightarrow C_\mathrm{ns}(\ell)\}$, with $d_\mathrm{ns}$ the unique squarefree integer with $\Q(\sqrt{d_\mathrm{ns}}) := \Q(E[\ell])^{C_\mathrm{ns}(\ell)}$;
        \item $H_\ell := \{x\in G : \det x\in (\F_\ell^\times)^2\}$, with $d_\ell := (-1)^{(\ell-1)/2}\cdot \ell$;
        \item $H_{-1} := \{x\in G : \det x\equiv 1\pmod{4}\}$, with $d_{-1} := -1$;
        \item $H_2 := \{x\in G : \det x\equiv \pm 1\pmod{8}\},$ with $d_2 := 2$.
    \end{enumerate} 
\end{notn}
It is not difficult to conclude from \Cref{bases} that $\{H_\Delta,H_\mathrm{ns},H_\ell,H_{-1},H_2\}$ forms an $\F_2$-basis for $\mathscr{H}_\mathcal{G}$, where $\mathcal{G}$ is the full inverse image of $C_\mathrm{ns}^+(\ell)$ inside $\GL(2,\Z/8\ell\Z)$. In order to take full advantage of this, we supply the following generalization of a result from Zywina \cite{zywina2020surjectivitymodellrepresentations}:

\begin{lem}\label{zywina}
    Suppose $E/\Q$ has potential supersingular reduction with $\im\rho_{E,\ell}\subseteq C_{\mathrm{ns}}^+(\ell)$ for some $\ell\ge 5$. Let $S$ be the collection of all primes $p\ne \ell$ satisfying either of the following:
    \begin{enumerate}
        \item $p = 2$ with $\nu_2(j_E) = 3,6,9$,
        \item $p>2$ with $p\mid\bar{\Delta}_E$.
    \end{enumerate}

    Then, the quadratic subfield of $K:=\Q(E[\ell])^{C_\mathrm{ns}(\ell)}$ is unramified outside of $S\cup \{\ell\}$. Furthermore, $K$ ramifies at $\ell$ if and only if $\rho_{E,\ell}(I_\ell)\nsubseteq C_\mathrm{ns}(\ell)$. Finally, if $\ell\equiv 1\pmod{4}$, then $K$ ramifies at all primes in $S$.
\end{lem}
\begin{proof}
    In \cite[Lemma 2.2 and Remark 2.3]{zywina2020surjectivitymodellrepresentations}, Zywina proves the stated result as far as it applies to the case when $\ell>13$. His reason for doing so is to take out the additional hypothesis that $E$ has potential supersingular reduction at $\ell$, and instead only use that $\im\rho_{E,\ell}\subseteq C_\mathrm{ns}^+(\ell)$. However, his proofs in no other way relies on the size of $p$, outside of his assertion that $\Q(E[\ell])^{C_\mathrm{ns}(\ell)}$ is unramified at $\ell$, which we amend using \Cref{master thm}.
\end{proof}
\begin{cor}\label{Zywina corollary}
    Given $E/\Q$ with $\im\rho_{E,\ell}\subseteq C_\mathrm{ns}^+(\ell)$ at $\ell\equiv 1\pmod{4}$, we have one of the following:\begin{enumerate}
        \item $\Q(\sqrt{d_\mathrm{ns}})$ ramifies precisely at the primes in $S$;
        \item $\ell = 5$ and $\rho_{E,5}(I_5)\nsubseteq C_\mathrm{ns}(5)$, in which case $\Q(\sqrt{d_\mathrm{ns}})$ ramifies precisely at the primes in $S\cup \{5\}$.
    \end{enumerate}
\end{cor}

Now, consider $\Q(E[8\ell])^{H_\mathrm{ns}} = \Q(E[\ell])^{C_\mathrm{ns}(\ell)} = \Q(\sqrt{d_{\mathrm{ns}}})$. We know that for primes $p>2$, $p\mid \bar{\Delta}_E$ if and only if $p\mid d_\mathrm{ns}$, with the exception of $p = \ell$ when $\ell = 5$ and $\rho_{E,5}(I_5)\nsubseteq C_\mathrm{ns}(5)$, in which case $\ell\mid d_\mathrm{ns}$, but $\ell\nmid \bar{\Delta}_E$. In particular, $d_\mathrm{ns}d_\Delta$ is congruent to some partial product of $\{d_\ell,d_{-1},d_2\}$ modulo $(\Q^{\times})^2$, with $d_\ell$ appearing if and only if $\ell = 5$ and $\rho_{E,5}(I_5)\nsubseteq C_\mathrm{ns}(5)$. Recalling that $H_\Delta\star H_\mathrm{ns}$ is the full inverse image of $C_\mathrm{ns}^+(2\ell)$, which we will just refer to as $C_\mathrm{ns}^+(2\ell)$, we can prove the following:
\begin{thm}\label{thm1}
    Suppose $E/\Q$ has $\im\rho_{E,\ell}\subseteq C_\mathrm{ns}^+(\ell)$ for some $\ell\equiv 1\pmod{4}$. If $\ell = 5$ and $\rho_{E,5}(I_5)\nsubseteq C_\mathrm{ns}(5)$, then $\im\rho_{E,40}$ is contained in $C_\mathrm{ns}^+(10)\star H_5$ or $C_\mathrm{ns}^+(10)\star H_5\star H_{-1}$. Otherwise, we have the following:\begin{enumerate}
        \item if $\ell\equiv 5\pmod{8}$, then $\im\rho_{E,8\ell}$ is contained in $C_\mathrm{ns}^+(2\ell)$ or $C_\mathrm{ns}^+(2\ell)\star H_{-1}$;
        \item if $\ell\equiv 1\pmod{8}$, then $\im\rho_{E,8\ell}$ is contained in $C_\mathrm{ns}^+(2\ell)$, $C_\mathrm{ns}^+(2\ell)\star H_{-1}$, $C_\mathrm{ns}^+(2\ell)\star H_2$, or $C_\mathrm{ns}^+(2\ell)\star H_{-1}\star H_2$.
    \end{enumerate}
    When $\ell\equiv 5\pmod{8}$ (including the special $\ell = 5$ case), it is also possible that $\im\rho_{E,8\ell}$ is contained in $H_\Delta\star H_2$, $H_\Delta\star H_{-1}\star H_2$, or $H_{\mathrm{ns}}\star H_{-1}\star H_2$, in which case we may take the appropriate intersections of subgroups to yield a sharper bound on what $\im\rho_{E,8\ell}$ is. Finally, assuming the notation above, these are the only $H\in \mathscr{H}_\mathcal{G}\setminus \{\mathcal{G}\}$ in which $\im\rho_{E,8\ell}$ can reside in general.
\end{thm}
\begin{proof}
    First, suppose $\ell = 5$ and $\rho_{E,5}(I_5)\nsubseteq C_\mathrm{ns}(5).$ Then, $d_{\mathrm{ns}}\in 10\cdot (\Q_5^\times)^2$, $d_\Delta \in 2\cdot (\Q_5^\times)^2$, and the quadratic number field associated to $d_\mathrm{ns}$ and $d_5d_{\Delta}$ two ramify at the same primes with the potential exception of $p = 2$. Thus, $\Q(\sqrt{d_\mathrm{ns}})$ is equal to $\Q(\sqrt{d_5d_\Delta})$,  $\Q(\sqrt{d_5d_\Delta d_{-1}})$, $\Q(\sqrt{d_5d_\Delta d_2})$, or $\Q(\sqrt{d_5d_\Delta d_{-1} d_2})$. However, checking congruence classes modulo $5$, the latter two do not live in $\Q_5(\sqrt{10}) = \Q_5(\sqrt{d_\mathrm{ns}})$, leaving us in the case of the first two, as required.

    Otherwise, we are in the case where $d_\mathrm{ns}\in u\cdot (\Q_\ell^\times)^2$. The proof of case (1) follows very similarly from the special $\ell = 5$ case, so we omit the proof. Similarly, when $\ell\equiv 1\pmod{8}$, since $2 = d_2$ is a quadratic residue modulo $\ell$, the analogue to the final step from the special $\ell = 5$ case does not apply, so we are left with all four cases.

    Finally, consider the rest of the possible subgroups in $\mathscr{H}_\mathcal{G}\setminus \{\mathcal{G}\}$. When $\ell\equiv 1\pmod{8}$, we cannot have $d_\mathrm{ns}$ or $d_\Delta$ live in any of the square classes corresponding to $\pm 2,\pm5,\pm 10$, so no such entanglements occur there. Thus, since these are the only relevant entanglements left, we conclude that our list is complete when $\ell\equiv 1\pmod{8}$. When $\ell\equiv 5\pmod{8}$, we can have $d_\Delta$ in the square classes corresponding to $\pm 2$ and $d_\mathrm{ns}$ in the square class corresponding to $-2$.
\end{proof}

\begin{rem}
    This resolves two unsolved cases from \cite[Theorem 1]{mayle2026rationalpointsmodularcurves}, namely that the modular curves with LMFDB labels \lstinline{58.812.61.a.1} and \lstinline{58.812.61.b.1} have no rational points (in fact, no $\Q_{29}$ points).
\end{rem}

This is what the literature calls a \emph{curious instance}, where $E/\Q$ having mod-$\ell$ image contained in $C_\mathrm{ns}^+(\ell)$ actually implies the mod-$8\ell$ image is contained in an even smaller group (looking at inverse images inside $\GL(2,\Z/8\ell\Z)$). We will explore examples like these in greater depth using different machinery shortly. 

Now, something that an observant reader might notice is that none of these index-$2$ subgroups of $G$ can live inside the subgroup of $\GL(2,\Z/8\ell\Z)$ corresponding to $C_\mathrm{ns}^+(\ell)\times C_\mathrm{ns}^+(4)$, since this subgroup is maximal. This should immediately tell us that when $\im\rho_{E,4}\subseteq C_\mathrm{ns}^+(4)$, there must be some entanglement occurring here. We will now consider this case by applying the group law to the subgroup of $\GL(2,\Z/8\ell\Z)$ corresponding to $C_\mathrm{ns}^+(\ell)\times C_\mathrm{ns}^+(4)$. We will now call this group $\mathcal{G}$.

Similar as before, it is not difficult to show that the subgroups $\{H_\Delta,H_\mathrm{ns},H_\ell,H_{-1},H_2\}$ defined analogously to those in \Cref{notation} form an $\F_2$-basis for $\mathscr{H}_\mathcal{G}$.

\begin{lem}
    Given $E/\Q$ with $\im\rho_{E,4}\subseteq C_\mathrm{ns}^+(4)$, $\Q(E[4])^{C_\mathrm{ns}(4)} = \Q(\sqrt{\Delta_E})$ is imaginary quadratic.
\end{lem}
\begin{proof}
    Since $C_\mathrm{ns}(4)$ is the index $2$ subgroup corresponding to square discriminant, the equality follows, and the fact that $\Q(E[4])^{C_\mathrm{ns}(4)}$ is imaginary follows from \Cref{imag}.
\end{proof}

In particular, this can only occur when $\Delta_E<0$. As before, since $H_\Delta\star H_\mathrm{ns}$ is the full inverse image of $C_\mathrm{ns}^+(4\ell)$, we will just refer to $H_\Delta\star H_\mathrm{ns}$ as $C_\mathrm{ns}^+(4\ell)$.

\begin{thm}\label{4p uniqueness}
    Assuming the notation from above, suppose $E/\Q$ has $\im\rho_{E,8\ell}\subseteq \mathcal{G}$ for some $\ell\equiv 1\pmod{4}$. If $\ell = 5$ and $\rho_{E,5}(I_5)\nsubseteq C_\mathrm{ns}(5)$, then $\im\rho_{E,40}\subseteq C_\mathrm{ns}^+(20)\star H_5$. Otherwise, we have the following:\begin{enumerate}
        \item if $\ell\equiv 5\pmod{8}$, then $\im\rho_{E,8\ell}$ is contained in $C_\mathrm{ns}^+(4\ell)$;
        \item if $\ell\equiv 1\pmod{8}$, then $\im\rho_{E,8\ell}$ is contained in $C_\mathrm{ns}^+(4\ell)$ or $C_\mathrm{ns}^+(4\ell)\star H_2$.
    \end{enumerate}
    In general, if $\ell\equiv 5\pmod{8}$, then $\im\rho_{E,8\ell}$ can also be contained in $H_\Delta\star H_{-1}\star H_2$ or $H_\mathrm{ns}\star H_{-1}\star H_2$, in which case we can take appropriate intersections of subgroups to yield a stricter bound on $\im\rho_{E,8\ell}$. This classification is also complete as far as possible $H\in \mathscr{H}_\mathcal{G}$ with $\im\rho_{E,8\ell}\subseteq H$.
\end{thm}
\begin{proof}
    The proof of this case follows very similarly to that of \Cref{thm1}, with the only additional necessary information being that $d_\Delta<0$.
\end{proof}
\begin{rem}
    The subgroup $C_\mathrm{ns}^+(20)\star H_5$ has associated modular curve with LMFDB label \lstinline{20.80.3.b.1}.
\end{rem}

The results from \Cref{thm1} and \Cref{4p uniqueness} imply \Cref{thm2} for all $\ell>5$, but does not quite give us the case when $\ell = 5$. Luckily, the $\ell = 5$ case will fall easily from our new machinery in the coming section.

\section{Background on Modular Curves and Étale Descent}\label{Modular Curves Background}

At this point, we transition to having our primary object of study being the modular curves instead of the elliptic curves themselves. As such, we now supply the necessary formal background on modular curves and their nice properties.

\subsection{Modular Curves} First, we supply the necessary background on the construction of modular curves. For a more in depth discussion, see \cite[Section 3]{zywina2015possibleimagesmodell}.
Given a natural number $N$, the \emph{principal congruence subgroup of level $N$}, denoted $\Gamma(N)$, is the kernel of the reduction map $\SL(2,\Z)\to \SL(2,\Z/N\Z)$. The group $\Gamma(N)$ acts on the extended upper half-plane $\mathfrak{h}^*=\mathfrak{h}\cup\Q\cup \{\infty\}$, and the quotient $\Gamma(N)\backslash\mathfrak{h}^*$ is a compact Riemann surface $X(N)$. Its function field $\C(X(N))$ is the field of $\Gamma(N)$-invariant functions on $\mathfrak{h}^*$ that are meromorphic on $\mathfrak{h}$ and at the cusps. Each such function has a $q$-expansion
$$\sum_{n= -m}^\infty c_n q^{n},\qquad q:=e^{2\pi i\tau/N},$$
with $c_n\in\C$.

Let $\mathcal{F}_N\subseteq \C(X(N))$ be the subfield of functions whose $q$-coefficients all lie in $\Q(\zeta_N)$, so that $\C(X(N))=\C\otimes_{\Q(\zeta_N)}\mathcal{F}_N$. For $N=1$ we have $\mathcal{F}_1=\Q(j)$, where $j$ is the \emph{modular $j$-invariant}, with expansion (in $q=e^{2\pi i\tau}$)
$$j = q^{-1} + 744 + 196884q + 21493760q^2+864299970q^3+\cdots.$$
The inclusion $\Gamma(N)\subseteq \SL(2,\Z)$ gives an inclusion $\Q(j)\subseteq \mathcal{F}_N$. This extension is Galois with group $\GL(2,\Z/N\Z)/\{\pm I\}$ (see \cite[Proposition 6.3 and Theorem 6.6]{ShimuraModularCurves}). Moreover, $\Q(\zeta_N)$ is algebraically closed in $\mathcal{F}_N$, and
$\Q(\zeta_N)(j)=\mathcal{F}_N^{\SL(2,\Z/N\Z)/\{\pm I\}}$.

Let $G\subseteq \GL(2,\widehat{\Z})$ be an open subgroup containing $-I$. When $G$ has level a multiple of $N$, we can identify $G$ a as a subgroup of $\GL(2,\Z/N\Z)$ and $\GL(2,\Z/N\Z)/\{\pm I\}$, allowing us to define $\mathcal{F}_N^G$ in the natural way. We also view $\SL(2,\Z)$ as a subgroup of $\GL(2,\widehat{\Z})$ and define
$$\Gamma_G:=G\cap\SL(2,\Z),$$
the inverse image of $G\cap \SL(2,\Z/N\Z)$ inside $\SL(2,\Z)$.

\begin{defn}\label{modular curves defn}
    Let $G\subseteq \GL(2,\widehat{\Z})$ be an open subgroup of level $N$ with $-I\in G$. Let $k_G\subseteq\Q(\zeta_N)$ be the fixed field of $\det G_N\subseteq(\Z/N\Z)^\times\cong\Gal(\Q(\zeta_N)/\Q)$. We define $X_G$ to be the unique smooth projective geometrically integral curve over $k_G$ with function field $\mathcal{F}_N^G$. When $\det G=\widehat{\Z}^\times$, we have $k_G=\Q$, and we call $X_G$ the \emph{modular curve} associated to $G$.
\end{defn}

The inclusion $\Q(j)\subseteq\mathcal{F}_N^G$ induces a morphism $\pi_G: X_G\to X_{\GL(2,\widehat{\Z})}=\mathbf{P}^1_\Q$ known as the $j$-map. This map gives $X_G$ its moduli interpretation:
\begin{prop}[{\cite[Proposition 3.3]{zywina2015possibleimagesmodell}}]
    Let $G\subseteq\GL(2,\widehat{\Z})$ be an open subgroup with $-I\in G$ and $\det G=\widehat{\Z}^\times$. Let $E/k$ be an elliptic curve defined over some characteristic $0$ field $k$ with $j_E\neq 0,1728$. Then $\rho_E(\Gal_k)$ is conjugate to a subgroup of $G$ if and only if $j_E\in\pi_G(X_G(k))$.
\end{prop}

More generally, let $H\subseteq G\subseteq \GL(2,\widehat{\Z})$ be open subgroups with $-I\in H$ and $\det H=\widehat{\Z}^\times$. Taking $N$ to be the level of $H$, the inclusion $\mathcal{F}_N^G\subseteq \mathcal{F}_N^H$ induces a morphism $\pi: X_H\to X_G$.

\begin{defn}\label{geom ab}
    With $H\subseteq G$ as above, $\pi: X_H\to X_G$ is \emph{Galois} over a number field $k$ if $k(X_G)\subseteq k(X_H)$ is a Galois extension. We say $\pi$ is \emph{geometrically Galois} if it is Galois over $\overline{\Q}$, and \emph{geometrically abelian} if in addition $\Gal(\overline{\Q}(X_H)/\overline{\Q}(X_G))$ is abelian.
\end{defn}

This will be the first of our two fundamental requirements on the covers we consider.

\begin{cor}
    Let $H\subseteq G\subseteq \GL(2,\widehat{\Z})$ be open subgroups with $-I\in H$ and $\det H = \widehat{\Z}^\times$. Then $\pi: X_H\to X_G$ satisfies:
    \begin{enumerate}
        \item $\pi_G\circ \pi = \pi_H$;
        \item $\deg\pi = [G:H]$;
        \item $\pi$ is geometrically Galois if and only if $\Gamma_H$ is normal in $\Gamma_G$. In that case $\pi$ is Galois over $\Q(\zeta_N)$ with Galois group $\Gamma_G/\Gamma_H$. Moreover, $\pi$ is Galois over $\Q$ if and only if $H$ is normal in $G$;
        \item for a number field $k$, $\Aut_k(X_H,\pi):=\{f\in \Aut_k(X_H) : \pi f = \pi\}$ is isomorphic to $\Aut(k(X_H)/k(X_G))$;
        \item if $H$ is normal in $G$, then
        $$\Aut_{\overline{\Q}}(X_H,\pi) = \Aut_{\Q}(X_H,\pi) \cong \Gal(\Q(X_H)/\Q(X_G))\cong G/H\cong\Gamma_G/\Gamma_H.$$
    \end{enumerate}
\end{cor}

Our second requirement is that $\pi: X_H\to X_G$ be étale, i.e. unramified everywhere. This is a geometric condition, so we may work with the associated cover of compact Riemann surfaces $\pi:\Gamma_H\backslash \mathfrak{h}^*\to \Gamma_G\backslash \mathfrak{h}^*$. It is a standard fact from the literature (see \cite[Proposition 1.37]{ShimuraModularCurves}) that this cover can ramify only over cusps and \emph{elliptic points} of $\Gamma_G\backslash\mathfrak{h}^*$. Here a point $\tau\in\mathfrak{h}$ is \emph{elliptic} for $\Gamma_H$ if its stabilizer in $\Gamma_H/\{\pm I\}$ is nontrivial, and the order of this stabilizer (which is $2$ or $3$ by \cite[Chapter 1.4]{ShimuraModularCurves}) is the \emph{order} of the elliptic point. For $h=2,3$ let $\nu_h(H)$ be the number of elliptic points of order $h$ on $\Gamma_H\backslash\mathfrak{h}^*$, and let $\nu_\infty(H)$ be the number of cusps. Specifically, we have the following:

\begin{lem}\label{etale criterion}
    $\pi: X_H\to X_G$ is étale if and only if
    $$\nu_h(H) = [G:H]\cdot\nu_h(G)$$ for $h=2,3,\infty$.
\end{lem}

A key fact we will use is that the $\nu_h$ are multiplicative over fiber products of modular curves of coprime level. Specifically, if $H_1,H_2\subseteq \GL(2,\widehat{\Z})$ have coprime levels $N_1,N_2$, respectively, then if we let $H_1\times H_2$ denote the corresponding subgroup of $\GL(2,\Z/N_1N_2\Z)\cong\GL(2,\Z/N_1\Z)\times\GL(2,\Z/N_2\Z)$, the curve $X_{H_1\times H_2}$ is the fiber product of $X_{H_1}$ and $X_{H_2}$ over $X_{\GL(2,\widehat{\Z})}$, and we have the following:
\begin{lem}\label{multiplicativity}
    If $H_1$ and $H_2$ have coprime levels, then $\nu_h(H_1\times H_2)=\nu_h(H_1)\,\nu_h(H_2)$ for $h=2,3,\infty$.
\end{lem}

If it is clear what subgroup we are referring to, we will often drop the reference to $H$ and simply write $\nu_h$ for $h = 2,3,\infty$.
\subsection{Twists of Curves} We now turn to the discussion of how we can classify \emph{twists} of a cover $\pi:X_H\to X_G$. This discussion is broadly based upon the work of Rakvi \cite{rakvi2023classificationgenus0modular}. We begin by supplying a formal definition of a twist of such a cover:
\begin{defn}
    Given a cover of nice curves $\pi: X\to Y$ defined over a field $k$, and an extension $K/k$, we define the \emph{automorphisms of $(X,\pi)$} defined over $K$ to be $\Aut_K(X,\pi) := \{f\in\Aut_K(X) : \pi f = \pi\}$.

    Similarly, we say that $(X',\pi')$ is a \emph{$K$-twist} of $(X,\pi)$ if $X'$ and $\pi'$ are both defined over $k$ and there exists some isomorphism $f: X_K\to X'_K$ defined over $K$ so that the following diagram commutes:
\[\begin{tikzcd}
	{X'_K} && X_K \\
	\\
	&& Y_K
	\arrow["f", from=1-1, to=1-3]
	\arrow["{\pi'}"', from=1-1, to=3-3]
	\arrow["\pi", from=1-3, to=3-3]
\end{tikzcd}\]
The collection of all $K$-twists up to $k$-isomorphism is then denoted $\mathrm{Twist}_K(X,\pi)$.
\end{defn}
\begin{lem}\label{twist modular?}
    Let $G\subseteq \GL(2,\widehat{\Z})$ be an open subgroup with $-I\in G$ with $k := k_G$ (see \Cref{modular curves defn}). If $(X,\pi)$ is a $\Q^{\mathrm{ab}}$-twist of $(X_G,\pi_G)$, then there exists some open subgroup $H\subseteq \GL(2,\widehat{\Z})$ with $-I\in H$ and $\det H = \det G$ so that $(X,\pi)\cong_k (X_H,\pi_H)$.
\end{lem}
\begin{proof}
    Let $k(\zeta_N)\subset \Q^{\mathrm{ab}}$ be a finite abelian extension over which
    $f: X_G\to X$ is defined, so that $\pi f=\pi_G$ over $k(\zeta_N)$.

    Choose $M$ with $N\mid M$ and such that the level of $G$ divides $M$. Then $X_G$ is the
    unique smooth projective geometrically integral curve over $k$ with function field
    $\mathcal{F}_M^G$, and $k(\zeta_N)(X_G)=k(\zeta_N)\cdot\mathcal{F}_M^G$.
    The map $f$ induces an isomorphism
    $$
        f^*:k(\zeta_N)(X)\xrightarrow{\sim}k(\zeta_N)(X_G),$$
    which is the identity on $k(\zeta_N)$. Furthermore, since $\pi f = \pi_G$, the induced maps on function fields gives $f^*\pi^* =\pi_G^*$, and $\pi_G^*j = j$, so $f^*(\pi^*j) = j$.

    Let $K:=f^*(k(X))$. Then $f^*$ restricts to an isomorphism $k(X)\xrightarrow{\sim}K$
    sending $\pi^*j$ to $j$, so $j\in K$. Moreover, since $N\mid M$ we have
    $k(\zeta_N)\subseteq k(\zeta_M)\subseteq\mathcal{F}_M$, hence
        $$\Q(j)\subseteq K\subseteq k(\zeta_N)\mathcal{F}_M^G\subseteq\mathcal{F}_M.$$
    Since $\mathcal{F}_M/\Q(j)$ is Galois with Galois group $\GL(2,\Z/M\Z)/\{\pm I\}$, the Galois
    correspondence gives a subgroup $H\subseteq\GL(2,\Z/M\Z)$ containing $-I$ with
    $K=\mathcal{F}_M^H$.

    Furthermore, the algebraic closure of $k$ inside $k(X)$ is precisely $k$ since $X$ is geometrically integral (see \cite[Corollary 2.14]{schemes}), so we conclude that $\det H= \det G$.

    Finally, $f^*:k(X)\to\mathcal{F}_M^H=k(X_H)$ is an isomorphism of $k(j)$-extensions.
    This then induces an isomorphism $f:X_H\xrightarrow{\sim}X$ defined over $k$, and
    since $f^*$ respects $j$ we get $\pi f=\pi_H$. Thus $(X,\pi)\cong(X_H,\pi_H)$ over $k$, as desired.
\end{proof}
We now supply the result which allows us to make any question about classifications of twists of $(X_H,\pi)$ feasible:
\begin{thm}
    Given a projection of nice curves $\pi: X\to Y$ defined over a field $k$, and a Galois extension $K/k$, then the map $$\theta: \mathrm{Twist}_K(X,\pi)\to H^1(\Gal(K/k),\Aut_K(X,\pi)),\qquad f\mapsto [(\sigma\mapsto f^{-1}\circ \sigma f)]$$ is a bijection.
\end{thm}
\begin{proof}
    While \cite[Proposition 5.3]{rakvi2023classificationgenus0modular} only proves this in the case where $k = \Q$, the same proof generalizes to any field $k$, as it is only reliant on \cite[Chapter III.1]{SerreGaloisCohomology}, which makes no restriction on $k$.
\end{proof}

\subsection{Galois Cohomology}
In this section, we will always take $G$ to be a topological group and $A$ an abelian $G$-module.
\begin{lem}
    Given a $1$-cocycle $\xi: G\to A$, $\ker\xi := \{x\in G : \xi(x) = 0\}$ is a closed subgroup of $G$.
\end{lem}
\begin{proof}
    Notice $0\in \ker \xi$ by definition. Suppose $x,y\in \ker\xi$. Then, $\xi(xy^{-1}) = \xi(x)\cdot x\cdot \xi(y^{-1}),$ where $\xi(x) = 0$ by assumption, forcing $\xi(xy^{-1}) = 0\cdot x\cdot \xi(y^{-1}) = 0$, as required. Finally, since cocycles are continuous by assumption, $\ker\xi$ is closed.
\end{proof}

\begin{prop}[{\cite[Proposition 3.1.6 and Corollary 3.1.7]{cohomologyofgroups}}]
    Let $G$ be a finite group and $A$ a $G$-module. Then, we have the following for all $q\ge 0$:\begin{enumerate}
        \item The order of $H^q(G,A)$ divides $|G|$;
        \item If there exists any $r\ge 1$ with $rA = 0$ and $\gcd(r,|G|) = 1$, then $H^q(H,A) = 0$ for all subgroups $H\subseteq G$.
    \end{enumerate}
\end{prop}

\begin{prop}[{\cite[Section 1.5 and Propositions 1.6.5 - 1.6.6]{cohomologyofnumberfields}}]
    Given a closed subgroup $H\subseteq G$, we have the following homomorphisms of cohomology groups for any $q\ge 1$:\begin{enumerate}
        \item We have the restriction homomorphism $$\mathrm{res}: H^q(G,A)\to H^1(H,A),\qquad [\xi]\mapsto [\xi|_H].$$ When $H\subseteq G$ is normal, $G/H$ has a natural action on $H^1(H,A)$ given by $$x\cdot [\xi] := [(g\mapsto (x\xi(g)x^{-1})]$$ for $x\in G$. In this case, the restriction map has image contained in $H^1(H,A)^{G/H}$;
        \item When $H\subseteq G$ is normal, we have the inflation homomorphism $$\mathrm{inf}: H^q(G/H,A^H)\to H^q(G,A),\qquad [\xi]\mapsto [i_*\pi^*\xi],$$ where $i: A^H\hookrightarrow A$ is inclusion.
    \end{enumerate}
    
    Together, when $H\subseteq G$ is normal and $q = 1$, we have the transgression homomorphism $$\mathrm{tg}: H^1(H,A)^{G/H}\to H^2(G/H,A^H)$$ defined in \cite[Proposition 1.6.5]{cohomnumberfields}, which makes the following sequence exact:$$0\rightarrow H^1(G/H,A^{H})\xrightarrow{\mathrm{inf}} H^1(G,A)\xrightarrow{\mathrm{res}} H^1(H,A)^{G/H}\xrightarrow{\mathrm{tg}} H^2(G/H,A^H)\xrightarrow{\mathrm{inf}} H^2(G,A).$$ This sequence is known as the inflation-restriction sequence.
\end{prop}
\begin{rem}
    We will never use the construction of the transgression homomorphism itself, and the definition relies on the boundary map and general group cohomology theory, which is unnecessary in the context of this paper.
\end{rem}

\begin{thm}\label{useful cohomology shit}
    Let $k$ be a field, $A$ an abelian finite $\Gal_k$-module, $\Gal_K\subseteq \Gal_k$ a normal subgroup acting trivially on $A$. Then we have the following:
    \begin{enumerate}
        \item If $[K:k]$ is relatively prime to $|A|$, then we have an isomorphism $H^1(\Gal_k,A)\xrightarrow{\sim} \Hom_{\Gal_k}(\Gal_K,A)$ defined by restriction to $\Gal_K$,
        \item The kernel of any $f\in \Hom_{\Gal_k}(\Gal_K,A)$ cuts out an $A$-extension of $K$ which is Galois over $k$,
        \item The field cut out by $\ker f$ for some $f\in \Hom_{\Gal_k}(\Gal_K,A)$ is abelian over $k$ if and only if $\Gal_k$ fixes $\im f\subset A$.
    \end{enumerate}
    In particular, if $f\in \Hom_{\Gal_k}(\Gal_K,A)$ is surjective and $\bar{K}^{\ker f}$ is abelian over $k$, then $\Gal_k$ has trivial action on $A$.
\end{thm}
\begin{proof}
    (1) Since $\Gal_K$ acts trivially on $A$, $H^1(\Gal_K,A) = \Hom(\Gal_K,A)$, so the inflation-restriction exact sequence gives us $$0\rightarrow H^1(\Gal(K/k),A)\xrightarrow{\mathrm{\mathrm{res}}} H^1(\Gal_k,A)\xrightarrow{\mathrm{\mathrm{inf}}}\Hom_{\Gal_k}(\Gal_K,A) \xrightarrow{\mathrm{\mathrm{tg}}} H^2(\Gal(K/k),A).$$ Then, since $|A|$ and $[K:k]$ are relatively prime, $H^q(\Gal(K/k),A) = 0$ for $q = 1,2$, reducing the exact sequence to the desired isomorphism.

    (2) This is equivalent to showing that $\Gal_L := \ker f \subseteq \Gal_k$ is normal. Given $\sigma\in \Gal_k$, $\tau\in \Gal_L$, since $f: \Gal_K\to A$ is $\Gal_k$-equivariant, $$f(\sigma\tau\sigma^{-1}) = \sigma\cdot f(\tau) = \sigma\cdot 0 = 0,$$ so $\sigma\tau\sigma^{-1}\in \ker f = \Gal_L$, as desired.

    (3) First, suppose $\Gal_k$ fixes $\im f\subseteq A$. Let $L := \bar{K}^{\ker f}$. We will show that $\sigma\tau\sigma^{-1} \equiv \tau\pmod{\Gal_L}$ for any $\sigma,\tau\in \Gal_k$. Since $f$ is $\Gal_k$-equivariant and $\Gal_k$ fixes $\im f$, $$f(\tau) = \sigma\cdot f(\tau) = f(\sigma\tau\sigma^{-1}).$$ Then, factoring $f$ through $\Gal_L =\ker f\subset \Gal_K$, we get that $$\tilde{f}(\tau \cdot \Gal_L) =f(\sigma\tau\sigma^{-1}\cdot \Gal_L),$$ where $\tilde{f}$ is injective. Thus, $\sigma\tau\sigma^{-1}\equiv \tau\pmod{\Gal_L}$ for any $\sigma,\tau\in \Gal_k$, making $\Gal_k/\Gal_L\cong \Gal(L/k)$ abelian, as desired.
    
    Conversely, suppose $L := \bar{k}^{\ker f}$ is abelian over $k$. Then, $\Gal_k / \Gal_L\cong \Gal(L/k)$ is abelian. Then, given $\sigma\in \Gal_k$ and $\tau\in \Gal_K$, the restriction homomorphism $\mathrm{\mathrm{res}}: \Gal_k\to \Gal(L/k)$ gives $\mathrm{\mathrm{res}}(\sigma\tau\sigma^{-1}) = \mathrm{\mathrm{res}}(\sigma)\mathrm{\mathrm{res}}(\tau) \mathrm{\mathrm{res}}(\sigma^{-1})= \mathrm{\mathrm{res}}(\tau)$ since $\Gal(L/k)$ is abelian. In particular, $\sigma\tau\sigma^{-1}\equiv \tau \pmod{\Gal_L}$, so $f(\sigma\tau\sigma^{-1}) = f(\tau)$ since $\Gal_L = \ker f$. Thus in order for $f$ to be $\Gal_k$-equivariant, we require that $\sigma\cdot f(\tau) = f(\sigma\tau\sigma^{-1}) = f(\tau)$, meaning that $\sigma$ acts trivially on $\im f\subset A$ for all $\sigma\in \Gal_k$. This completes the proof.
\end{proof}
\begin{cor}
    Assuming the notation above, if $|A|$ is prime, then for any normal subgroup $\Gal_K\subseteq \Gal_k$, every (equivalently, any) non-trivial $f\in \Hom_{\Gal_k}(\Gal_K,A)$ has $\bar{K}^{\ker f}$ abelian if and only if $\Gal_k$ acts trivially on $A$.
\end{cor}

\subsection{Skorobogatov’s Formulation}

Finally, we restrict our view to Galois cohomology over number fields.

\begin{defn}
    Given a Galois extension of number fields $K/k$ and an abelian $\Gal(K/k)$-module $A$, a cocycle class $[\xi]\in H^1(\Gal(K/k),A)$ \emph{splits} at some prime $\mathfrak{p}\in \Spec\mathcal{O}_k$ if $[\xi|_{D(\mathfrak{P}|\mathfrak{p})}] = 0$. Similarly, $[\xi]$ is \emph{unramified} at $\mathfrak{p}$ if $[\xi|_{I(\mathfrak{P}|\mathfrak{p})}] = 0$. When $[\xi]$ is unramified but does not split at $\mathfrak{p}$, we say that it is \emph{inert} at $\mathfrak{p}$.
    \end{defn}

    \begin{lem}\label{comm diag}
    Given a number field $k$, a $\Gal_k$-module $A$, and a normal subgroup $\Gal_K\subset \Gal_k$ fixing $A$, if $[K:k]$ is prime to $|A|$, then the following diagram commutes for any prime $\mathfrak{P}\in \Spec\mathcal{O}_K$ lying above $\mathfrak{p}\in \Spec\mathcal{O}_k$:
\[\begin{tikzcd}
	{H^1(\Gal_k,A)} && {\Hom_{\Gal_k}(\Gal_K,A)} \\
	{H^1(D_\mathfrak{p},A)} && {\Hom_{D_\mathfrak{p}}(D_\mathfrak{P},A)} \\
	{H^1(I_\mathfrak{p},A)} && {\Hom_{I_\mathfrak{p}}(I_\mathfrak{P},A)}
	\arrow["\sim", from=1-1, to=1-3]
	\arrow[from=1-1, to=2-1]
	\arrow[from=1-3, to=2-3]
	\arrow["\sim", from=2-1, to=2-3]
	\arrow[from=2-1, to=3-1]
	\arrow[from=2-3, to=3-3]
	\arrow["\sim", from=3-1, to=3-3]
\end{tikzcd}\]
\end{lem}
\begin{proof}
    This is essentially applying (1) in \Cref{useful cohomology shit} three times, and since all maps are induced by restriction, the diagram commutes.
\end{proof}

\begin{notn}
    Given a subset $S\subseteq \Spec \mathcal{O}_k$, we denote by $H^1_S(\Gal(K/k),A)$ the subgroup of $H^1(\Gal(K/k),A)$ unramified outside of $S$. Specifically, $H^1_S(\Gal(K/k),A)$ is the kernel of the restriction map $$\mathrm{res}_S:H^1(\Gal(K/k),A)\to \prod_{\mathfrak{p}\in\Spec\mathcal{O}_k\setminus S} H^1(I(\mathfrak{P}|\mathfrak{p}),A).$$
\end{notn}
Finally, we supply the following result formulated by Skorobogatov after being developed over the years, which will be the invisible giant doing much of the heavy lifting for us:

\begin{prop}[{\cite[Sections 5.2 - 5.3]{Skorobogatov_2001}}]\label{fun thm}
    Given an étale, geometrically abelian cover of nice curves $\pi: X\to Y$ defined over a number field $k$, let $S\subseteq \Spec \mathcal{O}_k$ be the collection of all primes either of bad reduction for $X$, of bad reduction for $Y$, or which divide $\deg\pi$. Then, $$\bigcup_{[\xi]\in H^1_S(\Gal_k,A)} \pi_{\xi}(X^\xi(k)) = Y(k),$$ where $A := \Aut_{\bar{k}}(X,\pi)$ and $(X^\xi,\pi_\xi)$ is the twist of $(X,\pi)$ corresponding to $[\xi]$.
\end{prop}

In the case of modular curves, this process becomes even nicer by the following result:
\begin{prop}[{\cite[Pages 209 - 213]{DeligneRapoport1973}}]
    $X_G$ admits a model over $\Z[1/N]$, where $N$ is the level of $G$, so in particular, $X_G$ has good reduction outside of primes dividing $N$.
\end{prop}

\section{Étale Descent on Modular Curves}\label{etale descent} Now, given an étale geometrically abelian cover $\pi: X_H\to X_G$ with $A := \Aut_{\bar{k}}(X_H,\pi)$, we hope to use the mechanism behind étale descent in one of two ways:\begin{enumerate}
    \item Classify the twists of $(X_H,\pi)$ in some meaningful way;
    \item Show that $H^1_S(\Gal_k,A) = 0$, in which case $\pi(X_H(k)) = X_G(k)$.
\end{enumerate}

If we were interested in specific covers of modular curves, then (1) would make the most sense, since it becomes a finite computation. However, we are hoping to have more generality to our results, so (1) only really makes sense if we can ensure the relevant twists are also modular curves. As we showed in \Cref{twist modular?}, we are guaranteed that twists of $(X_H,\pi)$ are modular curves when the isomorphism is defined over $\Q^{\mathrm{ab}}$, but this does not necessarily hold in general.

Now, suppose that $\pi$ is Galois over $\Q$. Then, $A =\Aut_{\bar{\Q}}(X_H,\pi) = \Aut_\Q(X_H,\pi)$, so in particular, $\Gal_\Q$ has trivial action on $A$. As such, $$H^1(\Gal_\Q,A) = \Hom(\Gal_\Q,A) \cong \Hom(\Gal_\Q^\mathrm{ab},A) = H^1(\Gal_\Q^{\mathrm{ab}},A),$$ where the isomorphism is induced by restriction. Thus, $\pi$ being Galois over $\Q$ forces us into the case where every relevant twist is defined over $\Q^{\mathrm{ab}}$. 

Furthermore, suppose $S\subseteq \Spec \Z$ is the collection of all prime divisors of the level of $H$ together with the divisors of $\deg\pi$. Then, given $f\in H_S^1(\Gal_\Q,A)$, we know that $\ker f$ cuts out a cyclotomic extension $K$ of $\Q$ of degree $\deg\pi$ unramified outside of $S$. Then, taking completions at every $(p)$ in $S$, we see that $K_\mathfrak{p}\subseteq \Q_p^{\mathrm{ab}}$ with ramification index given by $[K_\mathfrak{p}\cap \Q_p(\zeta_{p^\infty}):\Q_p]$. From this, it is not difficult to conclude that $K\subseteq \Q(\zeta_m),$ where $$m := \prod_{p\in S} p^{c_p},\qquad c_p := \begin{cases}
    0 & p = 2,\ 2\nmid \exp(A),\\
    2+\nu_2(\exp(A)) & p = 2,\ 2\mid\exp(A),\\
    1+\nu_p(\exp(A)) & \text{else}.
\end{cases}$$

Thus, any $f\in H_S^1(\Gal_\Q,A)$ can be identified via passage to the quotient with $\tilde{f}\in \Hom((\Z/m\Z)^\times,A)$. At this point, the following result of Rakvi bridges the gap between these twists of modular curves and their corresponding subgroup, leaving nothing else to be desired in this case:
\begin{lem}\label{rakvi lemma}
    Fix some isomorphism $\phi: G/H\xrightarrow{\sim} A$, and assign to every $\tilde{f}\in \Hom((\Z/m\Z)^\times,A)$ the subgroup $$H_f := \{g\in G :\phi(gH) = \tilde{f}(\det g)\}.$$ Then, the twist of $(X_H,\pi)$ corresponding to $f$ is precisely $(X_{H_f},\pi_f)$, where $\pi_f = \pi f$.
\end{lem}
\begin{proof}
    See discussion on \cite[Page 20]{rakvi2023classificationgenus0modular}.
\end{proof}

A rather useful corollary that falls from this is that if $\pi: X_H\to X_G$ is an étale abelian cover, then every twist of $(X_H,\pi)$ necessary to accumulate all rational points on $X_G$ (which are themselves modular curves) have level dividing the least common multiple of $\deg \pi$ and the level of $X_H$. From this, we can use the fact that the map $\pi: X_\mathrm{ns}^+(5)\times X_\mathrm{ns}^+(4) \to X_\mathrm{ns}^+(20)$ is étale and abelian (one can check this on \cite{lmfdb}) in order to conclude the following:
\begin{thm}
    Suppose $E/\Q$ is non-CM with $\im\rho_{E,\ell}\subseteq C_\mathrm{ns}^+(\ell)$ for some $\ell\equiv 1\pmod{4}$. Then either $\im\rho_{E,4\ell}\subseteq C_\mathrm{ns}^+(4\ell)$ or $\im\rho_{E,4} = \GL(2,\Z/4\Z)$.
\end{thm}
\begin{proof}
    See \Cref{4p uniqueness}, \Cref{thm1}, and the above discussion.
\end{proof}
\begin{rem}
    This statement can also be proven using \cite{BARAN2014273,cuspsandellipticpoints} to show that $\pi: X_\mathrm{ns}^+(\ell)\times X_\mathrm{ns}^+(4) \to X_\mathrm{ns}^+(4\ell)$ is étale for all $\ell\equiv 1\pmod{4}$, but we did enough work directly with index $2$ subgroups to make it unnecessary.
\end{rem}
\subsection{More Galois Cohomology}
Up until this point, we have used $\ell$ to refer to a prime in an arbitrary congruence class. In this section, for reasons which will become evident shortly, this no longer makes sense, and we will be fixing $\ell$. As will also become evident shortly, we will be working with towers of number fields and associated towers of primes. Unless is otherwise specified, we will always label prime ideals in accordance with the following diagram:
\[\begin{tikzcd}
	L && {\mathfrak{P}} && {\mathfrak{L}} \\
	K && {\bar{\mathfrak{p}}} && {\bar{\mathfrak{l}}} \\
	k && {\mathfrak{p}} && {\mathfrak{l}} \\
	\Q && {(p)} && {(\ell)}
	\arrow[no head, from=1-1, to=2-1]
	\arrow[no head, from=1-3, to=2-3]
	\arrow[no head, from=1-5, to=2-5]
	\arrow[no head, from=2-1, to=3-1]
	\arrow[no head, from=2-3, to=3-3]
	\arrow[no head, from=2-5, to=3-5]
	\arrow[no head, from=3-1, to=4-1]
	\arrow[no head, from=3-3, to=4-3]
	\arrow[no head, from=3-5, to=4-5]
\end{tikzcd}\]

Given a number field $k$, a proper abelian extension $K/k$, and an odd prime number $\ell$, we define $$\Omega(K/k;\ell) := \{S\subseteq \Spec\mathcal{O}_k : H_S^1(\Gal_k,A) = 0\text{ for all }\Gal_k\text{-modules }A\text{ with }|A|=\ell,\text{ and } \Gal_k^A = \Gal_K\},$$ where $$\Gal_k^A := \{\sigma\in \Gal_k : \sigma\cdot a = a\text{ for all }a\in A\}.$$ Our ultimate goal is to give conditions on $K$, $k$, and $\ell$ in order to make progress on what collections of primes live in $\Omega(K/k;\ell)\subseteq \mathcal{P}(\Spec\mathcal{O}_k)$. The motivation behind this is given by the following

\begin{lem}\label{motivation}
    Suppose we have a geometrically abelian étale degree $\ell$ cover of smooth projective curves $\pi: X\to Y$ defined over a number field $k$ with $K$ minimal among field extensions of $k$ over which $\pi$ is Galois. Then, if there exists $S\in \Omega(K/k;\ell)$ so that every prime lying above $\ell$ lives in $S$, and $X$ and $Y$ have good reduction outside $S$, we conclude $\pi(X(k)) = Y(k)$.
\end{lem}
\begin{proof}
    Since $A := \Aut_K(X,\pi) = \Aut_{\bar{k}}(X,\pi)$ is a $\Gal_k$-module with $|A| = \ell$ and $\Gal_k^A = \Gal_K$, $S\in \Omega(K/k;\ell)$ tells us that every twists of $(X,\pi)$ which is unramified outside $S$ is isomorphic over $k$ to $(X,\pi)$. The result then follows from \Cref{fun thm}.
\end{proof}

In order to make $\Omega(K/k;\ell)$ more tangible, we supply the following:

\begin{lem}
    Suppose $\ell$ does not divide $[K:k]>1$. Then, for any $S\subseteq \Spec\mathcal{O}_k$, the following are equivalent:\begin{enumerate}
        \item $S\in \Omega(K/k;\ell)$;
        \item There does not exist any $\F_\ell$-extension $L/K$ which is Galois non-abelian\footnote{By this we mean $\Gal(L/k)$ is non-abelian} over $k$ and is unramified at all primes $\bar{\mathfrak{p}}\in \Spec\mathcal{O}_K$ dividing $\mathfrak{p}\in S$.
    \end{enumerate}
\end{lem}
\begin{proof}
    The proof that (2) implies (1) follows from combining \Cref{useful cohomology shit} and \Cref{comm diag}. We show that (1) implies (2) by contrapositive. Suppose there exists such an extension $L/k$. Then, consider the $\Gal_k$-module $A := \Gal(L/K)$. Since $L/k$ is Galois, restricting $\Gal_k$ to $\Gal(L/k)$ yields an action on $A$ by conjugation. Furthermore, $H^1(\Gal_k,A) = \Hom_{\Gal_k}(\Gal_K,\F_\ell)$, with the canonical projection $\pi:\Gal_K \to \Gal_K/\Gal_L\cong \F_\ell$ being $\Gal_k$-equivariant. Since $L/K$ is unramified outside of $S$, we also conclude that $\pi$ is unramified outside of $S$. By the commutative diagram in \Cref{comm diag}, this implies $H_S^1(\Gal_k,A)\ne 0$, completing the proof.
\end{proof}

\subsection{Some Brief Class Field Theory}
From now on, we will always take $A$ to be a $\Gal_k$-module with $|A| = \ell$ not a divisor of $[K:k]$ and $\Gal_k^A = \Gal_K$. We will further assume $K\ne k$. Our general approach will be to prove that certain classes of primes cannot ramify in these extensions, so in particular, if we $S$ is solely made up of such primes, then any non-trivial $[\xi]\in H^1_S(\Gal_k,A)$ would correspond to an extension $L/K$ which is unramified at all primes. However, is another issue, and that is the primes in $\mathcal{O}_K$ lying above $\ell$. We have been unsuccessful in finding a generalizable result to limit when primes lying above $\ell$ can ramify in $L/K$ (which is relevant in our context, since $\ell$ corresponds to the degree of $\pi: X_H\to X_G$) since this corresponds to wild ramification, which is, as the name suggests, wildly unpredictable.

This is the primary reason why we must require the order of $A$ to be a fixed prime $\ell$ in all of our calculations, since our only known workaround is a direct class field theory computation, as we will briefly discuss next. It is not unreasonable to hope that with the incorporation of some Iwasawa theory, this result could be improved drastically to only rely on $K/k$, but for now, we will give a result which turns this into a finite computation in \lstinline{Magma}. The proof itself is rather technical and involves class field theory we have not used nor will we use again. For readers not familiar in the subject, the point of this lemma is that the question of relevant extensions $L/k$ which are unramified at primes outside of those dividing $\ell$ is a finite computation. 

\begin{lem}
    Given a number field $K$, suppose $L$ is an $\F_p$-extensions of $K$ unramified at all primes outside of those lying above $p>2$ in $\mathcal{O}_K$. Then, $L\subseteq K_\mathfrak{m},$ where $\mathfrak{m} := p^2\infty \mathcal{O}_K$. Specifically, they correspond to $\F_p$-quotients of $\mathrm{Cl}_\mathfrak{m}(K)\cong \Gal(K_\mathfrak{m}/K)$.
\end{lem}
\begin{proof}
    Class field theory tells us that if $L/K$ is unramified at all primes outside of the primes lying above $p$ in $\Spec\mathcal{O}_K$, then the only primes dividing the conductor $\mathfrak{f}(L/K)$ are those lying above $p$ and $\infty$. Let $\mathfrak{p}\in \Spec\mathcal{O}_K$ be a prime lying above $\ell$ with exponent $f$ in $\mathfrak{f}(L/K)$. We will show that $f\le 2e(\mathfrak{p}|p)$, so in particular, $\mathfrak{p}^f$ divides $(p)^2$. We will denote $e := e(\mathfrak{p}|p)$.

    Local reciprocity tells us that, when $L/K$ is totally ramified at $\mathfrak{p}$, $f$ is the smallest integer with $U_{K_\mathfrak{p}}^{(f)}\subseteq N_{L_{\mathfrak{P}}/K_\mathfrak{p}}(L_{\mathfrak{P}}^\times)$. We can relate this to the ramification subgroups of $G := \Gal(L_\mathfrak{P}/K_\mathfrak{p})$ since \cite[Corollary XV.2]{serre2013local} tells us that the largest integer $c$ with $G_c\ne \{1\}$ satisfies $f = \varphi(c)+1$, where $$\varphi(c) := \int_0^c\frac{dt}{[G_0:G_t]}\le c.$$ Then, \cite[Exercise IV.2.3]{serre2013local} tells us that this integer $c$ is a multiple of $p$ bounded from above by $$\frac{e(\mathfrak{P}|p)}{p-1} = \frac{e(\mathfrak{P}|\mathfrak{p})e(\mathfrak{p}|p)}{p-1} = \frac{pe}{p-1}.$$ Putting these together, we get that $$f = \varphi(c)+1 \le c+1 \le \left\lfloor \frac{pe}{p-1}\right\rfloor+1\le 2e$$ when $p>2$.
\end{proof}

From now on, we will always understand $\mathfrak{m} := \ell^2\infty \mathcal{O}_K$. Combining this with our previous lemma, we get the following corollary:
\begin{cor}\label{framework}
    Suppose every $\F_\ell$-quotient of $\mathrm{Cl}_\mathfrak{m}(K)$ corresponds to an extension $L/K$ which is not a non-abelian Galois extension of $k$. Then, if every $\F_\ell$-extension of $K$ which is Galois non-abelian over $k$ is unramified outside of the primes lying above some subset $S\subseteq \Spec\mathcal{O}_k$, we conclude that $$S\cup \{\mathfrak{l} : \mathfrak{l}\mid \ell\}\in \Omega(K/k;\ell).$$
\end{cor}

Thus, in order to ensure $S\cup \{\mathfrak{l} : \mathfrak{l}\mid \ell\}\in \Omega(K/k;\ell)$, when we can guarantee this nice property of $\mathrm{Cl}_\mathfrak{m}(K)$ in \lstinline{Magma}, it suffices to show that every relevant extension $L/K$ ramifies at some prime lying above $\mathfrak{p}\in S$. 

\subsection{Ramification in Non-Abelian Number Fields} First, consider the primes that ramify in $K/k$:

\begin{lem}\label{Qp triv or hom}
If $\mathfrak{p}\in\Spec\mathcal{O}_k$ does not divide $\ell$ and ramifies in $K/k$, then $H^1(D_\mathfrak{p},A) = H^1(I_\mathfrak{p},A) = 0$.
\end{lem}
\begin{proof}
 Notice that $I_{\bar{\mathfrak{p}}}\subseteq I_\mathfrak{p}$ is of index $e(K_{\bar{\mathfrak{p}}}/k_\mathfrak{p})$ which is prime to $\ell= |A|$, so (1) in \Cref{useful cohomology shit} tells us that we have the isomorphism$$\mathrm{\mathrm{res}}:H^1(I_\mathfrak{p},A)\xrightarrow{\sim} \Hom_{I_\mathfrak{p}}(I_{\bar{\mathfrak{p}}},A),\qquad [\xi]\mapsto \xi|_{I_{\bar{\mathfrak{p}}}}.$$ 

 Then, (2) in \Cref{useful cohomology shit} tells us that any non-trivial $f\in \Hom_{I_\mathfrak{p}}(I_{\bar{\mathfrak{p}}},A)$ corresponds to an $\F_\ell$-extension of $K_{\bar{\mathfrak{p}}}^{nr}$ which is Galois over $k_\mathfrak{p}^{nr}$. However, since $\ell\ne p$, we conclude that the only $\F_\ell$-extension of $K_{\bar{\mathfrak{p}}}^{nr}$ is $K_{\bar{\mathfrak{p}}}^{nr}(\pi^{1/\ell})$ for any uniformizer $\pi\in \mathcal{O}_{K_{\bar{\mathfrak{p}}}^{nr}}$. Then, this extension is necessarily abelian over $k_\mathfrak{p}^{nr}$ since $\zeta_\ell\in k_\mathfrak{p}^{nr}$, so (3) in \Cref{useful cohomology shit} tells us that either $H^1(I_\mathfrak{p},A) = \Hom_{I_\mathfrak{p}}(I_{\bar{\mathfrak{p}}},A) = 0$, or $I_\mathfrak{p}$ acts trivially on $A$, in which case $H^1(I_\mathfrak{p},A) = \Hom(I_\mathfrak{p},A)\cong \F_\ell$, since it is generated by a map whose kernel cuts out the unique $\F_\ell$-extension of $k_\mathfrak{p}^{nr}$.

 Finally, it remains to show that when $I_\mathfrak{p}$ acts non-trivially on $A$, we also get $H^1(D_\mathfrak{p},A) = 0$. If we consider the inflation-restriction sequence $$0\rightarrow H^1(D_\mathfrak{p}/I_\mathfrak{p}, A^{I_\mathfrak{p}}) \rightarrow H^1(D_\mathfrak{p},A)\rightarrow H^1(I_\mathfrak{p},A) = 0,$$ we see that $A^{I_\mathfrak{p}} = 0$ since $A$ is cyclic of prime order and $I_\mathfrak{p}$ acts non-trivially on $A$ by assumption. Thus, $H^1(D_\mathfrak{p},A) = 0$, as desired.
\end{proof}

In order to deal with other primes in $\mathcal{O}_k$, we supply the following result of Iwasawa:
\begin{prop}[\cite{iwasawa}]
    Suppose we have a tamely ramified extension of local fields $L_\mathfrak{P}/k_\mathfrak{p}$ with $q := |\mathcal{O}_{k_\mathfrak{p}}/\mathfrak{p}|$. Then, for any Frobenius element $\sigma\in \Gal(L_\mathfrak{P}/k_\mathfrak{p})$ and any $\tau$ in the inertia subgroup, $\sigma\tau\sigma^{-1} = \tau^q$.
\end{prop}
\begin{cor}
    Let $L_\mathfrak{P}/k_\mathfrak{p}$ be tamely ramified Galois extension of local fields with $q := |\mathcal{O}_{k_\mathfrak{p}}/\mathfrak{p}|$. Then, $L_\mathfrak{P}/k_\mathfrak{p}$ is abelian if and only if $e(L_\mathfrak{P}/k_\mathfrak{p})$ is a divisor of $q-1$.
\end{cor}

Combining these, we can prove the following:
\begin{lem}
    Assuming the notation above, let $L/K$ be an $\F_\ell$-extension of $K$ with $L/k$ Galois non-abelian. Suppose $\bar{\mathfrak{p}}\in \Spec \mathcal{O}_K$ lying above $\mathfrak{p}\in\Spec\mathcal{O}_k$ ramifies in $L/K$ and $\mathfrak{p}\nmid \ell$. Let $q := |\mathcal{O}_{k_\mathfrak{p}}/\mathfrak{p}|$. Then, we have the following:\begin{enumerate}
        \item $e(\bar{\mathfrak{p}}|\mathfrak{p}) = 1$;
        \item If $f(\bar{\mathfrak{p}}|\mathfrak{p}) = 1$, then $q\equiv 1\pmod{\ell}$;
        \item If $f(\bar{\mathfrak{p}}|\mathfrak{p}) = [K:k]$ and $\mathfrak{p}\nmid [K:k]$, then $q\not\equiv 1\pmod{\ell}$.
    \end{enumerate}
\end{lem}
\begin{proof}
    (1) See previous lemma.

    (2) If $f(\bar{\mathfrak{p}}|\mathfrak{p}) = 1$, then $K/k$ splits at $\mathfrak{p}$, so $D(\mathfrak{P}|\mathfrak{p}) \cong \Gal(L_\mathfrak{P}/K_{\bar{\mathfrak{p}}})\cong \F_\ell$, giving us $q\not\equiv 1\pmod{\ell}$ by the preceeding corollary;

    (3) If $f(\bar{\mathfrak{p}}|\mathfrak{p}) = [K:k]$, then $\Gal(L/k)\cong D(\mathfrak{P}|\mathfrak{p})\cong \Gal(L_\mathfrak{P}/k_\mathfrak{p})$, in which case $q\equiv 1\pmod{\ell}$ by the preceeding corollary.
\end{proof}

\begin{rem}\label{useful rem}
    Furthermore, when $f(\bar{\mathfrak{p}}|\mathfrak{p}) = [K:k]$ for some $\mathfrak{p}\nmid [K:k]$ with $q\equiv 1\pmod{\ell}$, we can easily conclude that $L/K$ splits at $\bar{\mathfrak{p}}$, since $L/K$ being inert would force $L/k$ totally inert at $\mathfrak{p}$. This will become useful later.
\end{rem}

Translating this to $\Omega(K/k;\ell)$, we get the following:
\begin{lem}\label{lem 2}
    Assuming the notation above, $S \in \Omega(K/k,\ell)$ if and only if $S\cup \{\mathfrak{p}\} \in \Omega(K/k,\ell)$ for any $\mathfrak{p}\in \Spec\mathcal{O}_k$ not dividing $\ell$ which satisfies any of the following:\begin{enumerate}
        \item $e(\bar{\mathfrak{p}}|\mathfrak{p})>1$;
        \item $f(\bar{\mathfrak{p}}|\mathfrak{p}) = 1$ and $q\not\equiv 1\pmod{\ell}$;
        \item $f(\bar{\mathfrak{p}}|\mathfrak{p}) = [K:k]$, $\mathfrak{p}\nmid [K:k]$, and $q\equiv 1\pmod{\ell}$.
    \end{enumerate}
\end{lem}
\begin{proof}
    Given such a prime $\mathfrak{p}\in\Spec\mathcal{O}_k$, if $S\cup \{\mathfrak{p}\}\in \Omega(K/k,\ell)$, then any subset is in $\Omega(K/k,\ell)$, so $S\in \Omega(K/k,\ell)$.
    
    Conversely, suppose $S\in \Omega(K/k,\ell)$. Then, there does not exist any $\F_\ell$-extension $L/K$ with $L/k$ Galois non-abelian and $L/K$ unramified outside of primes lying above those in $S$. Since no such extension ramifies at $\bar{\mathfrak{p}}$ by our previous result, we conclude $S\cup \{\mathfrak{p}\} \in \Omega(K/k,\ell)$.
\end{proof}

Finally, combining our results from \label{Qp triv or hom} and \Cref{lem 2}, and applying it to the framework outlined in \Cref{framework}, we get the following:
\begin{cor}\label{our goat}
    Suppose every $\F_\ell$ quotient of $\mathrm{Cl}_\mathfrak{m}(K)$ corresponds to an extension which is not a non-abelian Galois extension of $k$. Define $S := S_e\cup S_g\cup S_f$, where $S_e := \{\mathfrak{p} : e(\bar{\mathfrak{p}}|\mathfrak{p})>1\}$ and $$S_f := \{\mathfrak{p}\nmid[K:k] : f(\bar{\mathfrak{p}}|\mathfrak{p}) = [K:k]\text{ and }q\equiv 1\pmod{\ell}\},\qquad S_g := \{\mathfrak{p} : f(\bar{\mathfrak{p}}|\mathfrak{p})=1\text{ and }q\not\equiv 1\pmod{\ell}\}$$
    
    Then, $S\cup \{\mathfrak{l} : \mathfrak{l}\mid \ell\} \in \Omega(K/k;\ell)$. Furthermore, if by chance there does not exist any $\F_\ell$-extension of $K$ unramified outside of the primes above $\ell$ and some other collection $S'\subseteq \Spec\mathcal{O}_k$, then $S\cup \{\mathfrak{l} : \mathfrak{l}\mid \ell\}\cup S'\in  \Omega(K/k;\ell)$.
\end{cor}

\subsection{An Exceptional Application}
Now, let us return to the world of modular curves. Recall that Serre \cite{serre1972} proved that non-CM elliptic curves defined over the rationals never have mod-$p$ contained in $C_{\mathfrak{S}_4}$ whenever $p\ge 17$, where $C_{\mathfrak{S}_4}$ is the maximal subgroup whose image in $\PSL(2,\F_p)$ is isomorphic to $\mathfrak{S}_4$.

We understand the cases where $E/\Q$ has exceptional image mod-$p$ when $p = 11,13$, but the mod-$5$ case is particularly intriguing since $X_{\mathfrak{S}_4}(5)$ has genus $0$, and in particular, has infinitely many rational points. Another reason it is interesting because the $\mathfrak{S}_4$ subgroup of $\GL(2,\F_5)$ contains the normalizer of a split Cartan subgroup $C_{\mathrm{sp}}^+(5)$ as an index $\ell :=3$ subgroup. Furthermore, while $C_{\mathrm{sp}}^+(5)$ is not a normal subgroup of $C_{\mathfrak{S}_4}(5)$, restricting each to their elements with square determinant does yield a normal inclusion.

This then induces a geometrically abelian triple cover of modular curves $X_{\mathrm{sp}}^+(5)\to X_{\mathfrak{S}_4}(5)$. One can check in \cite{lmfdb} that this cover is unramified outside of its elliptic points of order $3$. In particular, taking fiber products on both sides, if $X_G$ has $\nu_3 = 0$, then the cover $$\pi: X_{\mathrm{sp}}^+(5)\times X_G\to X_{\mathfrak{S}_4}(5)\times X_G$$ is étale geometrically abelian, and becomes Galois minimally over $\Q(\sqrt{5})$.

Now, recall that modular curves have good reduction outside of the primes dividing their level. Thus, if $S\in \Omega(K/k;\ell)$ contains all primes in $\Spec\mathcal{O}_k$ dividing $15 N$, where $N$ is the level of $G$, then we conclude that $\pi$ induces an isomorphism at the level of $k$-rational points. When $k = \Q$, this is particularly nice:
\begin{lem}\label{Q case}
    Let $X_G$ be a modular curve of level $N$ with $5\nmid N$ and $\nu_3 = 0$. If every prime $p\mid N$ has either $p\not\equiv 1,2,4,8\pmod{15}$ or $p = 2$, then $\pi$ induces a surjective map on rational points.
\end{lem}

\begin{proof}
    Let $k := \Q$, $K := \Q(\sqrt{5})$, and $\ell := 3$. One can check in \lstinline{Magma} that, when $\mathfrak{m} := 9\infty \mathcal{O}_K$, all $\F_3$-quotients of $\mathrm{Cl}_\mathfrak{m}(K)$ correspond to extensions of $k$ which are not non-abelian Galois.

    Then, applying \Cref{our goat}, $5$ is the only prime which ramifies in $K/\Q$, every prime congruent to $\pm 1\pmod{5}$ split in $K/\Q$, and every prime congruent to $\pm 2\pmod{5}$ are totally inert. Thus, enforcing $p\not\equiv 1\pmod{3}$ when $p$ splits in $K/\Q$, and $p\equiv 1\pmod{3}$ when $p$ is inert, we conclude that $p = 5$ and all primes $p\equiv 7,11,13,14\pmod{5}$ live in the set $S$ defined in \Cref{our goat}. Finally, consider $p = 2$. Thanks to \cite{lmfdb}, one can check that no $\mathfrak{S}_3$ extensions of $\Q$ containing $\Q(\sqrt{5})$, unramified outside of $\{2,3,5\}$, and with $7$-adic completion \lstinline{7.2.1.0a1.1} exist. As such, since $7$ is totally inert in $K/\Q$, by \Cref{useful rem}, we can apply the latter statement in \Cref{our goat} to get that $S\cup \{2,3\} \in \Omega(K/\Q;3)$. Defining $X_G$ to have level $N$ then forces every divisor of $15N$ to exist in $S\cup \{2,3\}$, completing the proof. 
\end{proof}

Furthermore, one can check in \cite{lmfdb} that $X_\mathrm{ns}^+(N)$ has no elliptic points of order $3$ if and only if there exists $p\mid N$ with $p\not\equiv 2\pmod{3}$. Combining this with our previous results, we get the following:
\begin{thm}
    Let $E/\Q$ be a non-CM elliptic curve, and suppose $\im\rho_{E,\ell}\subseteq C_\mathrm{ns}^+(\ell)$ for some $\ell\equiv 1\pmod{3}$. If $\ell\equiv \pm 2\pmod{5}$ or $\im\rho_{E,3^\infty}\subsetneq \GL(2,\Z_3)$, then either $\im\rho_{E,5}= C_\mathrm{ns}^+(5)$ or $\im\rho_{E,5^\infty} = \GL(2,\Z_5)$. 
\end{thm}
\begin{proof}
    Suppose $\im\rho_{E,\ell}\subseteq C_\mathrm{ns}^+(\ell)$ for some $\ell\equiv 1\pmod{3}$. If $\im\rho_{E,5}$ is contained in a maximal subgroup of $\GL(2,\F_5)$, \cite{lemos2017serresuniformityconjectureelliptic,lemos2018casesserresuniformityproblem} tells us that it is either $C_{\mathfrak{S}_4}(5)$ or $C_\mathrm{ns}^+(5)$. 

    If $\ell\equiv \pm 2\pmod{5}$, then our previous result applies to $G := C_\mathrm{ns}^+(\ell)$, forcing $\im\rho_{E,5}\subseteq C_{\mathrm{sp}}^+(5)$, which is impossible. Similarly, if $\im\rho_{E,3^\infty}\subsetneq \GL(2,\Z_3)$, then by \Cref{thrm mod 3}, $\im\rho_{E,3}\subseteq C_\mathrm{ns}^+(3)$, where our previous result applies to $G:= C_\mathrm{ns}^+(3)$, forcing the impossibility that $\im\rho_{E,5}\subseteq C_{\mathrm{sp}}^+(5)$. 

    Thus, in either case, if $\im\rho_{E,5}\subsetneq \GL(2,\F_5)$, then $\im\rho_{E,5}\subseteq C_\mathrm{ns}^+(5)$. Recall that this is only possible if $\im\rho_{E,5}= C_\mathrm{ns}^+(5)$ or is the index $3$ subgroup given by LMFDB label \lstinline{5.30.0.b.1}. However, since the latter modular curve is a double cover of $X_\mathrm{sp}^+(5)$, the result of \cite{lemos2018casesserresuniformityproblem} forces us into the former, so $\im\rho_{E,5} = C_\mathrm{ns}^+(5)$.
\end{proof}

Finally, since we worked so hard to prove results about $\Omega(K/k;\ell)$ for (almost) arbitrary number fields $k$, we consider the case where $k := \Q(\sqrt{d})$ for select squarefree integers $d$ in our current application. 

An interesting phenomenon occurs when $d<0$. Specifically, checking $k := \Q(\sqrt{-d})$ over all square-free $d\le 200$ with $5\nmid d$ (in order to ensure $K :=k(\sqrt{5})$ is totally ramified at primes lying above $5$ in $\mathcal{O}_k$), \lstinline{Magma} finds non-trivial $\F_3$-quotients of $\mathrm{Cl}_{\mathfrak{m}}(K)$ which correspond to non-abelian Galois extensions of $k$, where $\mathfrak{m} := 9\infty \mathcal{O}_K$. This is somehow linked to the Cohen-Lenstra heuristics (see \cite{ellenberg2026recentprogresscohenlenstraheuristics}).

However, many squarefree integers $d>0$ do not admit such a quotient of $\mathrm{Cl}_\mathfrak{m}(K)$, for instance $d = 2,6,7,11,13,14,18,19.$ For the sake of not being repetitious, we will prove an analogous result to \Cref{Q case} for $k := \Q(\sqrt{2})$, with the process being very much the same for other $d$ values, so long as $5\nmid d$. Our key for doing so is the following:

\begin{lem}
    Given squarefree $d$ not a multiple of $5$, let $k := \Q(\sqrt{d})$, $K := k(\sqrt{5})$, and let $\bar{\mathfrak{p}}\in\Spec\mathcal{O}_K$ be a prime lying above $\mathfrak{p}\in\Spec\mathcal{O}_k$ lying above $(p)\in\Spec\Z$. Then, we have the following: \begin{enumerate}
        \item $e(\bar{\mathfrak{p}}|\mathfrak{p}) = 2$ if and only if $p = 5$;
        \item $f(\bar{\mathfrak{p}}|\mathfrak{p}) = 2$ if and only if $\left(\frac{5}{p}\right) = -1$ and $\left(\frac{d}{p}\right)\in \{0,1\}$.
    \end{enumerate}
\end{lem}
The proof of this result (which we omit) follows from casework taking completions of $k$ at $\mathfrak{p}$ and determining under which cases $K_{\bar{\mathfrak{p}}} = k_\mathfrak{p}(\sqrt{5})$ is the unique quadratic unramified extension.

\begin{cor}
    Assuming the notation above, if $d = 2$, then $f(\bar{\mathfrak{p}}|\mathfrak{p}) = 2$ if and only if $p = 2$ or $p\equiv 7, 17, 23, 33\pmod{40}$.
\end{cor}

Now, consider the collections $S_e$, $S_f$, and $S_g$ as defined in \Cref{our goat}. Since the only primes in $\mathcal{O}_k$ that ramify in $K/k$ are those dividing $5$, we get $$S_e := \{\mathfrak{p} : p = 5\}.$$

Then, $S_f$ and $S_g$ are constructed as follows:\begin{align*}
    S_f &= \{\mathfrak{p}\nmid 2 : f(\bar{\mathfrak{p}}|\mathfrak{p})=2\text{ and }p^{f(\mathfrak{p}|p)}\equiv 1\pmod{3}\}\\
    &= \left\{\mathfrak{p}\nmid 2 : p\equiv 7,17,23,33\pmod{40}, \left(\frac{2}{p}\right)\in\{0,1\},\text{ and }p^{f(\mathfrak{p}|p)}\equiv 1\pmod{3}\right\}\\
    &= \left\{\mathfrak{p}\nmid 2 : p\equiv 7,17,23,33\pmod{40}\text{ and }p\equiv 1\pmod{3}\right\}\\
    &= \{\mathfrak{p} : p\equiv 17,73,97,103\pmod{120}\},\\[2ex]
    S_g &= \{\mathfrak{p} : f(\bar{\mathfrak{p}}|\mathfrak{p})=e(\bar{\mathfrak{p}}|\mathfrak{p}) = 1\text{ and }p^{f(\mathfrak{p}|p)}\equiv 2\pmod{3}\}\\
    &= \{\mathfrak{p} : f(\bar{\mathfrak{p}}|\mathfrak{p})=e(\bar{\mathfrak{p}}|\mathfrak{p}) = 1,\ f(\mathfrak{p}|p) = 1\text{ and }p\equiv 2\pmod{3}\}\\
    &= \left\{\mathfrak{p} : \left(\frac{5}{p}\right) = 1,\ \left(\frac{2}{p}\right) \in \{0,1\}, \text{ and }p\equiv 2\pmod{3}\right\}\\
    &= \{\mathfrak{p}: p\equiv 11,29,59,101\pmod{120}\}.
\end{align*}
Thus, applying the conclusion from \Cref{our goat}, we get that $$S_e\cup S_f\cup S_g \cup \{\mathfrak{l}:\ell=3\} = \{\mathfrak{p}:p = 3,5\text{ or }p\equiv 7,11,29,59,74,97,101,103\pmod{120}\}\in \Omega(K/k;3).$$
\begin{thm}
    Let $X_G$ be a modular curve of level $N$ with $5\nmid N$ and $\nu_3 = 0$. If every prime $p\mid N$ has either $p = 3$ or $p\equiv 7,11,29,59,74,97,101,103\pmod{120}$, then $$\pi: X_\mathrm{sp}^+(5)\times X_G\to X_{\mathfrak{S}_4}(5)\times X_G$$ induces a surjection on $\Q(\sqrt{2})$-rational points.
\end{thm}
\begin{proof}
    See discussion above.
\end{proof}

\newpage

\pagestyle{empty}
\printbibliography
\end{document}